%% file: optimal_bets_v5.tex
\documentclass{article}
\usepackage{amsmath,amssymb,amsthm,mathtools,microtype}
\usepackage{algorithm}
\usepackage{algpseudocode}
\usepackage{graphicx}
\usepackage{xcolor}
\definecolor{link}{HTML}{105B7B}
\usepackage[round,authoryear]{natbib}
\usepackage[colorlinks,linkcolor=link,citecolor=link,urlcolor=link]{hyperref}
\usepackage{fullpage}

\newtheorem{theorem}{Theorem}
\newtheorem{lemma}[theorem]{Lemma}

\newtheorem{proposition}[theorem]{Proposition}
\newtheorem{corollary}[theorem]{Corollary}

\input{symbol.tex}

\title{Leave-One-Out Testing by Betting}
\author{Francesco Orabona\\
King Abdullah University of Science and Technology (KAUST)\\
Thuwal, 23955-6900, Kingdom of Saudi Arabia\\
\texttt{\small francesco@orabona.com}}
\date{}

\begin{document}

\maketitle

\begin{abstract}
Testing by betting turns a hypothesis test into a game: the bets cannot gain money in expectation under the null hypothesis, so a large final wealth is evidence against it. In this framework, the bets are usually sequential. Instead, I consider the case in which the whole sample is available at once and the goal is to test if independent observations have mean zero, against a positive mean. Building on the leave-one-out approach of Zhu and Duchi (\href{https://arxiv.org/abs/2609.05360}{arXiv:2609.05360}), I introduce the leave-one-out betting game where the bet on each observation can use all the others and only the final wealth is constrained. For observations in a known interval, a classical result implies that this game gives \emph{all} the tests with exact size that do not depend on the order of the sample. Then, I show that using the upper bound and randomizing the method of Zhu and Duchi gives a test with exact size and the best worst-case power, which I call LOOT-Bets. If the upper bound is unknown, I show how to randomize a test of Zhu and Duchi to increase its power. I prove that both randomized tests are admissible. Moreover, LOOT-Bets is the only choice of the leave-one-out bets that is admissible, optimal on binary observations, never less likely to reject when the level increases, and never more powerful when we add to the observations some noise that preserves their mean. Inverting LOOT-Bets gives a confidence interval for the mean of a bounded random variable, which generalizes the randomized Clopper--Pearson interval, with exact coverage for any mean strictly inside the known interval and, for i.i.d.\ observations, optimal asymptotic width. In my simulations, with sample sizes from $10$ to $10^5$, its mean width was smaller than the ones of three state-of-the-art methods in all the $63$ settings I tried.
\end{abstract}

\section{Introduction}
\label{sec:intro}

Many questions in statistics and machine learning reduce to asking if the mean of some bounded observations is larger than a given value. For example, one might want to know if a classifier is more accurate than a baseline, or if a treatment has a positive effect. The testing-by-betting framework~\citep{shafer2021} answers these questions with a betting game. A bettor starts with 1 dollar and bets on the observations. The game is designed so that in expectation there is nothing to gain if the null hypothesis is true. Hence, if the bettor ends with a lot of money, it is evidence that the null hypothesis is false.

Betting is usually \emph{sequential}, that is, payoffs arrive one at a time and each bet may use only the payoffs already seen. Moreover, wealth must stay nonnegative after every bet. This is natural when the data arrive over time and it must be possible to stop at any moment. However, in many applications the sample size is fixed and known beforehand, and only the decision after looking at all the observations matters. So, in this paper I ask the following question: \emph{how should one bet when the whole sample is available at once?}

Sequential betting algorithms have also been used in this setting~\citep{Waudby-SmithR24,VoracekO25,MartinezR26}, but they do not fully exploit it. Indeed, they must process the sample in some order, even if the order carries no information, and each bet ignores all the observations that come later. A more flexible approach is suggested by the recent work of \citet{ZhuD26}. They do not design a betting game, but they prove the validity of p-values using Lagrange multipliers, where the multiplier of each observation depends on all the other ones. Here, I interpret these multipliers as \emph{bets that are placed all together}. In this way, only the final wealth has to be nonnegative and each bet can use the information from all the other payoffs.

This might seem only a different way to write the same test. Instead, the leave-one-out bets have a special role. By a result of \citet{hoeffding1977}, for payoffs in a known interval, a \emph{symmetric} test, that is, a test that does not depend on the order of the sample, rejects with probability exactly $\alpha$ for all the distributions in the null hypothesis \emph{if and only} if its rejection probability is $\alpha$ times the final wealth of some leave-one-out bets. Moreover, the power of the test is determined by the sum of these bets. So, designing a test with exact size is the same as designing leave-one-out bets, and a powerful test must bet as much as possible.

Then, the question is which leave-one-out bets are optimal. I show that it is enough to change slightly the multipliers of \citet{ZhuD26} using the known upper bound on the payoffs, and reinterpret them as bets (Section~\ref{sec:max}). I call the resulting rule \emph{LOOT-Bets}, for Leave-One-Out Testing Bets. I show that its final wealth gives a test with exact size and the best worst-case power, and no other test can improve its power against some alternatives without losing power against others. Moreover, this rule is not only one of the possible good choices. I show that it is the only one with four natural properties: it is optimal on binary observations, no other test can improve it, a larger level never makes it harder to reject, and adding noise that preserves the mean never increases its power. Without a known upper bound on the payoffs, no nontrivial symmetric test can have an exact size. For this case, I show that using the final wealth of the multipliers of \citet{ZhuD26} as a rejection probability improves the test for which they were designed.

\noindent\textbf{Contributions.} The contributions of this paper are the following.
\begin{itemize}
 \item I introduce the leave-one-out betting game, for a sequence of payoffs of known length. By the results of \citet{hoeffding1977}, the leave-one-out bets give \emph{all} the symmetric tests with exact size, and the nontrivial ones need a known upper bound (Section~\ref{sec:loo}).
 \item A derivation of LOOT-Bets from four requirements on the test, for a known upper bound (Theorem~\ref{thm:characterization}). They imply that every bet must satisfy a simple condition: either the worst payoff takes all the money, or the best one gives exactly the wealth that is needed to reject with probability 1. This condition determines all the bets, and it can be solved in closed form (Section~\ref{sec:bounded}).
 \item The optimality of LOOT-Bets, for a known upper bound. It has the largest worst-case power among all tests of the same level, it is admissible, and for binary observations it is the uniformly most powerful randomized binomial test (Sections~\ref{sec:coins}, \ref{sec:bounded}, and~\ref{sec:optimality}).
 \item A randomized version of the test of \citet{ZhuD26} for an unknown upper bound (Section~\ref{sec:max}). It is always at least as powerful as the original test, and it is admissible, while the original one is not. It also gives a method to combine independent e-values that no other valid method can improve on some samples without being worse on others (Section~\ref{sec:optimality}).
 \item Confidence intervals for the mean of a bounded random variable, obtained by inverting LOOT-Bets, which generalize the randomized Clopper--Pearson intervals. They have exact coverage at any sample size and, for i.i.d.\ observations, the best possible asymptotic width, both at a fixed confidence level and when the level tends to 1 (Section~\ref{sec:ci}). In simulations against three state-of-the-art methods, LOOT-Bets had the smallest mean width in all the $63$ settings considered, and on average the tightest lower confidence bounds in $35$ settings out of $36$ (Section~\ref{sec:numerics}).
\end{itemize}

\section{Related work}\label{sec:related}

\noindent\textbf{Leave-one-out methods.}
The closest work is \citet{ZhuD26}, who test if nonnegative observations have mean at most 1. Using Lagrangian duality, they prove that a p-value is valid if there exist nonnegative multipliers, functions of the other observations, that satisfy a certain inequality. They mention betting only to point out a \emph{difference}, because their multipliers depend on the observations on both sides of the current one. However, they become bets if all the bets are placed together, see Appendix~\ref{app:maxadm}. These bets are fair if each payoff has mean zero given all the other ones. \citet{ming2026combining} study the analogous property for nonnegative variables with mean at most 1, which they call \emph{co-validity}, but they consider constant bets. Moreover, \citeauthor{ZhuD26} do not randomize and they assume no upper bound. In FLOE~\citep*{xuLiuSutherland2026}, instead, leave-one-out payoffs help choose a single bet on the next observation.

\noindent\textbf{Characterizations of valid tests.}
\citet{hoeffding1977} characterized the symmetric functions of i.i.d.\ observations with expectation zero for all the distributions with some given moments. In Section~\ref{sec:loo}, I interpret these functions in terms of leave-one-out bets. For bounded observations with a fixed conditional mean given the past, \citet{Clerico25} proved that sequential bets give all the \emph{e-values}, that is, nonnegative variables with expectation at most 1 under the null hypothesis, that no other e-value can improve. The same paper shows that this is not true for i.i.d.\ observations that can take more than two values. In this case, the leave-one-out bets give all the symmetric tests with exact size (Corollary~\ref{cor:exact}). More generally, \citet{larssonRamdasRuf2026} characterized all the e-values for hypotheses defined by constraints on expectations. The independence of the observations is not a constraint of this kind.

\noindent\textbf{Randomized tests for bounded data.}
\citet{schlag2008} rounded each observation at random to one of the two endpoints, and proved that the randomized binomial test on the rounded data has the best worst-case power for i.i.d.\ observations. LOOT-Bets has the same guarantee, but it does not discard the spread of the data, so its power is never smaller. In fact, I show that no noise that preserves the mean can increase its power, and I use this property to derive it. For binary observations, \citet{stevens1950} used randomization to make the coverage of the Clopper--Pearson interval exact, and \citet{Voracek24} proved that the one-sided versions of this interval are optimal. Here, I generalize the interval of Stevens to bounded observations. The interval of \citet{gaffke2005} generalizes instead the Clopper--Pearson interval without randomization. It is asymptotically optimal, even when the confidence level tends to 1~\citep{ming2026}, and I prove the same for my interval (Appendix~\ref{app:regimes}). However, \citet{ming2026} also proved that its test can be improved, while LOOT-Bets is admissible (Theorem~\ref{thm:admissible}).

\noindent\textbf{Sequential betting.}
\citet{DubinsS65} studied \emph{bold play}, which at each step bets all the money, or just enough to reach the goal if this is less. LOOT-Bets uses the same two bets, but it takes the smaller one only after averaging each of them over all the orders of the sample. \citet{Cover74} linked betting to hypothesis testing on binary data, and proved that for fair coin tosses sequential bets can produce the most powerful randomized test. The wealth of sequential betting strategies was then used to prove concentration inequalities~\citep{orabona2018,JunO19}, and to construct confidence intervals and sequences for the mean of bounded observations~\citep{OrabonaJ21,Waudby-SmithR24}. For a fixed sample size, they were sharpened by STaR-Bets~\citep{VoracekO25} and by the Gaussian-efficient bets of \citet{MartinezR26}. The latter have the best possible asymptotic width, as LOOT-Bets. To remove the dependence on the order of the sample, \citet{Waudby-SmithR24}, \citet{ramdasManole2026} and \citet{VovkW24} average the final wealth over the orders. Instead, the two bets in LOOT-Bets are averages of single bets (Appendix~\ref{app:affine}).

\section{Testing and leave-one-out betting}
\label{sec:loo}

In this section, we define the testing problem and the associated betting scheme.

Let $\bc\triangleq (c_1,\ldots,c_n)$ be $n$ independent payoffs in $[-a,b]$, where $a,b>0$ are known. Their distributions may differ, but they share an unknown mean $\theta$. The problem is to test the null hypothesis $H_0\colon \theta=0$ against the alternative $H_1\colon \theta>0$. The sample size $n$ and the \emph{level} $\alpha\in (0,1)$ are fixed before seeing the data, and under $H_0$ the probability of rejecting must be at most $\alpha$.

Write $\bc_{-i}$ for $\bc$ with its $i$th entry removed. We say that a function is \emph{symmetric} if its value does not depend on the order of its arguments. Before seeing the sample, we fix a bounded, measurable, and symmetric function $x$. Then, the bet on $c_i$ is the amount $x(\bc_{-i})$, computed from every other payoff and never from $c_i$ itself. We use the same function for all the payoffs, because the order of the sample carries no information. We will see that nothing is lost in this way, if we want a test with exact size that does not depend on the order (Corollary~\ref{cor:exact}). Starting with wealth $1$, the final wealth is
\begin{equation}
\label{eq:wealth}
\Wealth(\bc)
\triangleq 1 + \sum_{i=1}^{n} c_i\, x(\bc_{-i})\,.
\end{equation}
All the bets are placed together, so only the final wealth is constrained and a single bet may exceed the starting dollar. For example, on each of two coin tosses that pay $\pm1$, we can bet $\$1.50$ if the other one is a head and $\$0.50$ if it is a tail. The final wealth is $\$4$ with two heads and zero in all the other cases.

We say that the bets are \emph{feasible} if $0\le\Wealth(\bc)\le1/\alpha$ on every sample. In this case, $\alpha\Wealth(\bc)$ is in $[0,1]$ and it can be used as a rejection probability: draw $U$ uniformly on $(0,1)$, independently of the sample, and reject $H_0$ if $U<\alpha\Wealth(\bc)$, as in the uniformly randomized Markov's inequality of \citet{ramdasManole2026}.
Wealth above $1/\alpha$ would be wasted, because there the test already rejects with probability 1.

To calculate the rejection probability, observe that the bet on $c_i$ is fixed given the other payoffs, so
\begin{equation}
\label{eq:fair}
 \E[c_i\, x(\bc_{-i}) \mid \bc_{-i}]
 = x(\bc_{-i})\, \E[c_i \mid \bc_{-i}]
 = \theta\, x(\bc_{-i}),
\end{equation}
where the last equality uses the independence of the payoffs. Hence, for feasible bets it holds that
\begin{equation}\label{eq:power}
 \Pr\{\text{reject }H_0\}
 = \alpha\, \E[\Wealth(\bc)]
 = \alpha + \alpha\theta \sum_{i=1}^{n} \E[x(\bc_{-i})],
\end{equation}
where the first equality uses the definition of $U$ and the second one uses \eqref{eq:wealth} and \eqref{eq:fair}.

Under $H_0$ it holds that $\theta=0$, so the expected wealth is $1$ and the rejection probability, called the \emph{size} of the test, is exactly $\alpha$. If the wealth is only nonnegative, the size is at most $\alpha$, because the rejection probability given the sample is $\min\{\alpha\Wealth(\bc),1\}\le\alpha\Wealth(\bc)$. Under $H_1$, \eqref{eq:power} is the \emph{power} of the test, and it increases with the sum of the expected bets. Hence, the design problem is to make the bets as large as possible while keeping them feasible. A level-$\alpha$ test is \emph{uniformly most powerful} if no other level-$\alpha$ test has larger power under any alternative. It is \emph{admissible} if no other level-$\alpha$ test has at least the same power against every alternative, and a larger one against some of them.

\noindent\textbf{Why leave-one-out bets.}
We say that a test is symmetric if its rejection probability is a symmetric function of the payoffs. The scheme above might seem only one of the many possible ways to use the whole sample. Instead, \emph{all the symmetric tests with exact size are of this kind}. This is a consequence of two theorems of \citet{hoeffding1977}.
\begin{corollary}\label{cor:exact}
Consider a symmetric test with rejection probability $\phi(\bc)$ given the sample.
\begin{enumerate}\setlength{\itemsep}{0pt}
 \item[(a)] The test rejects with probability $\alpha$ for any independent payoffs in $[-a,b]$ with mean $0$ if and only if $\phi(\bc)=\alpha\Wealth(\bc)$ on every sample, where $\Wealth(\bc)$ is the final wealth \eqref{eq:wealth} of the feasible bets given by some bounded, measurable, and symmetric function $x$.
 \item[(b)] The test rejects with probability $\alpha$ for any independent payoffs in $[-a,\infty)$ with mean $0$ if and only if $\phi(\bc)=\alpha$ on every sample.
\end{enumerate}
\end{corollary}
\begin{proof}
In both parts, the ``if'' direction is immediate, using \eqref{eq:power} for part (a). For the other direction, observe that the test rejects with probability $\E[\phi(\bc)]$. So, by assumption it holds that $\E[\phi(\bc)-\alpha]=0$ for any independent payoffs with mean $0$, and in particular for the i.i.d.\ ones that take a finite number of values. The function $\phi-\alpha$ is symmetric, because $\phi$ is, and it is bounded, because $\phi$ is in $[0,1]$. Hence, by \citet[Theorem~1A]{hoeffding1977}, there is a symmetric function $h$ such that $\phi(\bc)=\alpha+\sum_{i=1}^nc_i\,h(\bc_{-i})$ on every sample. Moreover, if the payoffs are in $[-a,b]$, $h$ can be chosen bounded by his Lemma~2. Hence, the bets given by $x=h/\alpha$ have final wealth $\phi/\alpha$, and they are feasible because $0\le\phi\le1$. This proves (a). Part (b) is his Theorem~2A, because the payoffs are unbounded.
\end{proof}

Part (a) says that there is no loss of generality in using leave-one-out bets if we want a symmetric test with exact size. The proof uses only i.i.d.\ payoffs, so the same is true if we require an exact size only for them. Part (b) says that, without a known upper bound, the only symmetric test with exact size is the one that ignores the data and rejects with probability $\alpha$.

In the next section, we design our first leave-one-out betting scheme in the easier case of binary payoffs.

\section{Warm-up: the binary case}
\label{sec:coins}

We start from the case in which each payoff takes only two values. Here, the two constraints on the wealth determine the optimal bets, and the resulting test is a classical one.

Suppose that each payoff is either $-a$ or $b$. The payoffs are i.i.d., because their common mean $\theta$ fixes the probability of $b$, that is, $p\triangleq(a+\theta)/(a+b)$. Let $K$ be the number of payoffs equal to $b$, so under $H_0$ it holds that $K\sim\operatorname{Bin}(n,p_0)$, where $p_0\triangleq a/(a+b)$. The function $x$ is symmetric, so the bet on a payoff depends only on how many of the other $n-1$ payoffs are equal to $b$. With a small abuse of notation, we denote it by $x(k)$ if they are $k$. If the sample has $k$ payoffs equal to $b$, each of them sees $k-1$ others and wins $b\,x(k-1)$, while each of the remaining $n-k$ payoffs sees $k$ of them and loses $a\,x(k)$. Hence, the final wealth depends on the sample only through $k$. In the same way, we denote it by $\Wealth(k)$, and from \eqref{eq:wealth} it holds that
\begin{equation}\label{eq:count}
 \Wealth(k) = 1 + bk\, x(k-1) - a(n-k)\, x(k), \qquad k = 0, \ldots, n,
\end{equation}
where we omit the terms with a zero coefficient, that is, $x(-1)$ at $k=0$ and $x(n)$ at $k=n$.

\noindent\textbf{Two ceilings on every bet.}
How much can we bet? Each of the two constraints on the wealth gives an upper bound on every bet. To see it, denote by $\allin(0),\ldots,\allin(n-1)$ the bets for which $\Wealth(0)=\cdots=\Wealth(n-1)=0$, and by $\enough(0),\ldots,\enough(n-1)$ the ones for which $\Wealth(1)=\cdots=\Wealth(n)=1/\alpha$. By \eqref{eq:count}, they are the only solutions of
\begin{equation}\label{eq:recursion}
 \begin{aligned}
  a(n-k)\,\allin(k)&=1+bk\,\allin(k-1), & k&=0,\ldots,n-1,\\
  bk\,\enough(k-1)&=1/\alpha-1+a(n-k)\,\enough(k), & k&=n,\ldots,1,
 \end{aligned}
\end{equation}
calculated one at a time, the first ones starting from $\allin(0)=1/(an)$ and the second ones from $\enough(n-1)=(1/\alpha-1)/(bn)$. For any other bets, $\Wealth(k)\ge0$ and $\Wealth(k)\le1/\alpha$ give the same relations with $\le$ in place of the equalities. The coefficients of the bets are nonnegative, so by induction, forward in $k$ for the first relation and backward for the second one, any feasible bets \emph{must} satisfy
\begin{equation}\label{eq:ceilings}
 x(k) \le \min\{\allin(k),\, \enough(k)\}, \qquad k = 0, \ldots, n-1\,.
\end{equation}
We call the first ones the \emph{all-in} bets, because they lose all the money if at least one payoff is $-a$, and the second ones the \emph{just-enough} bets, because they reach exactly the wealth $1/\alpha$ if at least one payoff is $b$. Neither ceiling is feasible in general, because it takes care of only one constraint: betting $\allin(k)$ can give a wealth larger than $1/\alpha$ if all the payoffs are equal to $b$, and betting $\enough(k)$ can give a negative wealth if they are all equal to $-a$. The next theorem shows that the smaller of the two ceilings is always feasible, and that the resulting test is the randomized binomial test, which is known to be optimal.

\begin{theorem}\label{thm:binary}
The bets $x^*(k)\triangleq\min\{\allin(k),\enough(k)\}$ are feasible, and no feasible choice of bets has a larger bet at any $k$. Moreover, rejecting when $U<\alpha\Wealth(K)$ gives the randomized binomial test, which is uniformly most powerful among all level-$\alpha$ tests against $\theta>0$.
\end{theorem}
\begin{proof}
The second claim is \eqref{eq:ceilings}. For the first one, if $\enough(k-1)\le\allin(k-1)$, then by \eqref{eq:recursion} it holds that
\[
 a(n-k)\,\allin(k)=1+bk\,\allin(k-1)\ge1+bk\,\enough(k-1)=1/\alpha+a(n-k)\,\enough(k)>a(n-k)\,\enough(k)\,.
\]
So, once $\enough$ is the smaller ceiling, it remains the smaller one. Hence, there is $s\in\{0,\ldots,n\}$ such that $x^*(k)=\allin(k)\le\enough(k)$ for $k<s$ and $x^*(k)=\enough(k)<\allin(k)$ for $k\ge s$. By the definition of the two ceilings, it holds that $\Wealth(k)=0$ for $k<s$ and $\Wealth(k)=1/\alpha$ for $k>s$. For $k=s$, the bets in \eqref{eq:count} are $\allin(s-1)$ and $\enough(s)$. Replacing $\enough(s)$ with the larger $\allin(s)$ gives wealth $0$ if $s<n$, while for $s=n$ there is no such bet and the wealth is positive. Replacing $\allin(s-1)$ with $\enough(s-1)$, which is not smaller, gives wealth $1/\alpha$ if $s>0$, while for $s=0$ there is no such bet and the wealth is at most $1$. So, $0\le\Wealth(s)\le1/\alpha$, and the bets are feasible.

This means that the test rejects with probability $1$ if $K>s$ and $0$ if $K<s$, and its size is $\alpha$ because the bets are feasible. So, it is the randomized binomial test. For any $\theta>0$, the likelihood ratio is an increasing function of $K$, so by the \citet{neyman1933} lemma this test is uniformly most powerful.
\end{proof}

Rejecting only when the wealth is $1/\alpha$ gives the binomial test without randomization (Appendix~\ref{app:monotone}).

\section{From binary to bounded payoffs}\label{sec:bounded}

The recursions \eqref{eq:recursion} count how many payoffs are equal to $b$, so they cannot be used if the payoffs take any value in $[-a,b]$. How should we bet in this case? In this section, we do not guess a formula. Instead, we list four properties that a good test should have, and we show that they determine all the bets. As in the binary case, the solution is the smaller of an all-in and a just-enough bet, and both have a closed form.

\noindent\textbf{Four requirements.}
Denote by $x_\alpha$ the bets that we use at level $\alpha$, and by $\psi_\alpha(\bc)\triangleq\alpha\Wealth(\bc)$ the rejection probability given the sample. First, on binary payoffs we already know the optimal test, so we want to recover it. Second, the test should be admissible, otherwise we could improve it for free. Third, we want the tests to be \emph{nested}, that is, $\psi_\alpha(\bc)$ must be nondecreasing in $\alpha$ on every sample, because it should not be harder to reject if we accept a larger probability of error. Fourth, adding noise to the payoffs without changing their mean should not help us. To state it formally, we say that $\widetilde c$ is a \emph{mean-preserving spread} of $c$ if $\E[\widetilde c\mid c]=c$. An example is the \emph{random rounding} of \citet[Section~2]{schlag2008}: given $c$, set $\widetilde c=b$ with probability $(a+c)/(a+b)$ and $\widetilde c=-a$ otherwise.

The next theorem shows that there is only one way to satisfy all these requirements.
\begin{theorem}\label{thm:characterization}
There is exactly one family of feasible bets $x_\alpha$, for $\alpha\in(0,1)$, on the payoffs in $[-a,b]$ such that:
\begin{enumerate}\setlength{\itemsep}{0pt}
 \item[(i)] on payoffs in $\{-a,b\}$, the test at each level is the randomized binomial test of Theorem~\ref{thm:binary};
 \item[(ii)] at each level, the test is admissible when both the null hypothesis and the alternative contain only i.i.d.\ payoffs;
 \item[(iii)] the tests are nested;
 \item[(iv)] at each level, for i.i.d.\ payoffs with positive mean, the power does not increase if we replace the payoffs with i.i.d.\ mean-preserving spreads in $[-a,b]$.
\end{enumerate}
This family is LOOT-Bets, that is, the bets \eqref{eq:bet} below.
\end{theorem}

In the rest of this section, we prove this theorem. First, we show that the four requirements imply a condition on every bet. Then, we show that this condition determines the bets, we solve it, and we verify that the solution satisfies the four requirements.

\noindent\textbf{A condition on every bet.}
In the proof of Theorem~\ref{thm:binary}, we saw that the wealth is $0$ if $k<s$ and $1/\alpha$ if $k>s$. So, if we change one payoff from $-a$ to $b$, any positive rejection probability becomes $1$. This property makes sense for any payoffs. Indeed, denote by $\psi_\alpha(c,\by)$ the rejection probability on a sample with a payoff $c$ and the other payoffs $\by\in[-a,b]^{n-1}$, where the order does not matter. Then, we can write it as
\begin{equation}\label{eq:endpoint}
 \boxed{\psi_\alpha(-a,\by)=0\quad\text{or}\quad\psi_\alpha(b,\by)=1}\,.
\end{equation}
On both samples, the bet on the first payoff is $x_\alpha(\by)$. So, this condition says that either the worst payoff $-a$ takes all the money, or the best payoff $b$ gives exactly the wealth $1/\alpha$. We will show that the four requirements imply \eqref{eq:endpoint} for every $\by$. The next lemma shows that this condition is also sufficient to be admissible, even considering only the alternatives with a given mean.
\begin{lemma}\label{lem:endpoint}
Let $\psi(\bc)$ be the rejection probability of a symmetric test that satisfies \eqref{eq:endpoint} for every $\by\in[-a,b]^{n-1}$, and that rejects with probability $\alpha$ for any i.i.d.\ payoffs in $[-a,b]$ with mean $0$. Fix $0<\theta<b$. If a level-$\alpha$ test has at least the same power for any i.i.d.\ payoffs in $[-a,b]$ with mean $\theta$, then its rejection probability averaged over all the orders of the sample is equal to $\psi(\bc)$ on every sample.
\end{lemma}
The proof is in Appendix~\ref{app:undominated}. The idea is that, if the payoffs strictly inside $[-a,b]$ are fixed, the test rejects when the number of payoffs equal to $b$ is large enough, as the randomized binomial test. So, the proof uses again the optimality of tests of this kind.

\noindent\textbf{Small and large levels.}
For some levels, the requirements determine the test immediately. Recall that $p_0=a/(a+b)$ is the probability of $b$ for binary payoffs with mean $0$. If $\alpha\le p_0^n$, the randomized binomial test can reject only if all the payoffs are equal to $b$, with probability $\alpha/p_0^n$. So, if we round the payoffs and then we use this test, the rejection probability given the original sample is
\[
 \frac{\alpha}{p_0^n}\prod_{i=1}^n\frac{a+c_i}{a+b}=\alpha\prod_{i=1}^n\left(1+\frac{c_i}a\right)\,.
\]
In the same way, if $\alpha\ge1-(1-p_0)^n$, the randomized binomial test can accept only if all the payoffs are equal to $-a$, with probability $(1-\alpha)/(1-p_0)^n$. So, after the rounding, the rejection probability given the original sample is
\[
 1-\frac{1-\alpha}{(1-p_0)^n}\prod_{i=1}^n\frac{b-c_i}{a+b}=1-(1-\alpha)\prod_{i=1}^n\left(1-\frac{c_i}b\right)\,.
\]
Both tests have exact size, because the payoffs are independent with mean $0$. Moreover, both satisfy \eqref{eq:endpoint}, because the first probability is $0$ if at least one payoff is $-a$, and the second one is $1$ if at least one payoff is $b$. By (i) and (iv), our test has at least the same power as the test on the rounded payoffs, for any i.i.d.\ payoffs with positive mean. So, by Lemma~\ref{lem:endpoint} the two tests are equal, that is, on every sample it holds that
\begin{equation}\label{eq:outer}
 \psi_\alpha(\bc)=
 \begin{cases}
  \alpha\prod_{i=1}^n(1+c_i/a), & \alpha\le p_0^n,\\
  1-(1-\alpha)\prod_{i=1}^n(1-c_i/b), & \alpha\ge1-(1-p_0)^n\,.
 \end{cases}
\end{equation}

For the levels between these two ranges, the tests are nested by (iii). So, it holds that
\[
 p_0^n\prod_{i=1}^n\left(1+\frac{c_i}a\right)\le\psi_\alpha(\bc)\le1-(1-p_0)^n\prod_{i=1}^n\left(1-\frac{c_i}b\right)\,.
\]
Together with \eqref{eq:outer}, this shows that at \emph{every} level
\begin{equation}\label{eq:interior}
 \psi_\alpha(\bc)=0\ \text{ only if }\ \min_ic_i=-a,
 \qquad
 \psi_\alpha(\bc)=1\ \text{ only if }\ \max_ic_i=b\,.
\end{equation}

\noindent\textbf{When can we increase a bet?}
We can now prove \eqref{eq:endpoint} at every level. The idea is that, if it is not true, we can bet a bit more. For this, we need that $\psi_\alpha$ is continuous in each payoff, if the other ones are fixed. This follows from (ii) and (iv), as we show in Appendix~\ref{app:continuity}.

Let $\by\in(-a,b)^{n-1}$, and suppose by contradiction that $\psi_\alpha(-a,\by)>0$ and $\psi_\alpha(b,\by)<1$. By \eqref{eq:interior}, it also holds that $0<\psi_\alpha(c,\by)<1$ for $c\in(-a,b)$. So, by the continuity in $c$, $\psi_\alpha(c,\by)$ is between two constants strictly inside $(0,1)$ for all $c\in[-a,b]$. Now, we increase the bet $x_\alpha(\by)$ by a small amount $\varepsilon>0$, for all the permutations of $\by$. This changes the wealth only on the samples that contain the payoffs $\by$ and any other payoff $c$, and it changes the rejection probability by at most $\alpha n\max\{a,b\}\varepsilon$. So, if $\varepsilon$ is small enough, the bets are still feasible. By \eqref{eq:power}, the power does not decrease against any alternative, and it increases for the i.i.d.\ payoffs with positive mean that are equal to each value in $\by$ with positive probability. This is impossible, because by (ii) the test is admissible.

Hence, \eqref{eq:endpoint} is true for any $\by\in(-a,b)^{n-1}$, that is, $\psi_\alpha(-a,\by)(1-\psi_\alpha(b,\by))=0$. The left-hand side is continuous in each payoff in $\by$, so we can move the payoffs to $-a$ or $b$ one at a time, and the equality is true for any $\by\in[-a,b]^{n-1}$.

\noindent\textbf{The condition determines the bets.}
We now show that at most one choice of feasible bets satisfies \eqref{eq:endpoint}. Fix the level and $r\in\{0,\ldots,n-1\}$ payoffs in $(-a,b)$, and suppose that the other $N\triangleq n-r$ payoffs are in $\{-a,b\}$. As in the binary case, denote by $\Wealth(k)$ the final wealth if $k$ of these $N$ payoffs are equal to $b$, and by $x(k)$ the bet if the other payoffs are the $r$ fixed ones, $k$ payoffs equal to $b$, and $N-1-k$ payoffs equal to $-a$. Then, as in \eqref{eq:count}, it holds that
\begin{equation}\label{eq:conditionalcount}
 \Wealth(k)=1+G(k)+bk\,x(k-1)-a(N-k)\,x(k), \qquad k=0,\ldots,N,
\end{equation}
where $G(k)$ is the sum of the gains on the $r$ fixed payoffs. The bets on these payoffs see only $r-1$ payoffs in $(-a,b)$. So, we can use induction on $r$ and assume that $G(k)$ is known, while for $r=0$ it is $0$.

Suppose that the $N$ payoffs are independent and equal to $b$ with probability $p_0$, so that they have mean $0$, and let $K\sim\operatorname{Bin}(N,p_0)$. The expected gain on each of them is $0$, so $\E[\alpha\Wealth(K)]=\alpha(1+\E[G(K)])$, which is known. Moreover, by \eqref{eq:endpoint}, if $\alpha\Wealth(k)>0$ then $\alpha\Wealth(k+1)=1$. So, $\alpha\Wealth(k)$ is $0$ below a threshold and $1$ above it, and there is only one function of this kind with a given expectation. Hence, all the $\Wealth(k)$ are determined, and \eqref{eq:conditionalcount} gives $x(0),\ldots,x(N-1)$ one at a time.

\noindent\textbf{Solving the condition.}
It remains to find the bets that satisfy \eqref{eq:endpoint}. As in the binary case, we first consider the two equalities separately, that is, we look for bets that always lose all the money if a payoff is $-a$, and for bets that always reach $1/\alpha$ if a payoff is $b$. We already know two final wealths with these properties: they are the two rejection probabilities in \eqref{eq:outer} divided by $\alpha$, now used at any level. Which bets give these wealths? Define $P(t)\triangleq\prod_{j=1}^n(1+tc_j)$ and $P_{-i}(t)\triangleq\prod_{j\ne i}(1+tc_j)$, so that the two products in \eqref{eq:outer} are $P(1/a)$ and $P(-1/b)$. By the product rule, it holds that $P'(t)=\sum_{i=1}^nc_iP_{-i}(t)$, as used by \citet[equation (18)]{ZhuD26}. Hence, integrating it on $[0,1/a]$ and on $[-1/b,0]$ and using $P(0)=1$, we obtain
\begin{equation}\label{eq:products}
 1+\sum_{i=1}^{n}c_i\,\allin(\bc_{-i})=P(1/a)\ge0,
 \qquad
 1+\sum_{i=1}^{n}c_i\,\enough(\bc_{-i})=1/\alpha-(1/\alpha-1)P(-1/b)\le1/\alpha,
\end{equation}
where the bets are
\begin{equation}\label{eq:integrals}
 \allin(\bc_{-i})\triangleq\int_0^{1/a}P_{-i}(t)\dd t,
 \qquad
 \enough(\bc_{-i})\triangleq(1/\alpha-1)\int_{-1/b}^{0}P_{-i}(t)\dd t\,.
\end{equation}
Both integrals are positive, because $1+tc_j\ge0$ for $t\in[-1/b,1/a]$ and $P_{-i}(0)=1$. Moreover, $\allin$ and $\enough$ are \emph{multi-affine}, that is, affine in each argument separately. They are symmetric functions of $\bc_{-i}$, so they are leave-one-out bets. On binary payoffs, they are the all-in and just-enough bets of Section~\ref{sec:coins}, and this is why we use the same names. In Appendix~\ref{app:affine}, I also show that they are the averages of two simple sequential rules over all the orders of the sample.

\begin{algorithm}[t]
\caption{LOOT-Bets: Leave-One-Out Testing Bets}
\label{alg:loop}
\begin{algorithmic}[1]
\Require Payoffs $c_1,\ldots,c_n\in[-a,b]$, bounds $a,b>0$, level $\alpha\in(0,1)$
\State Set $q=\lceil n/2\rceil$ and compute the nodes $s_1,\ldots,s_q\in(0,1)$ and the weights $v_1,\ldots,v_q$ of the Gauss--Legendre quadrature on $[0,1]$
\State Compute $P(s_l/a)=\prod_{j=1}^n(1+s_lc_j/a)$ and $P(-s_l/b)=\prod_{j=1}^n(1-s_lc_j/b)$ for $l=1,\ldots,q$
\For{$i=1,\ldots,n$}
 \State $\allin(\bc_{-i})=\frac{1}{a}\sum_{l=1}^{q}v_l\frac{P(s_l/a)}{1+s_lc_i/a}$ \ and \ $\enough(\bc_{-i})=\frac{1/\alpha-1}{b}\sum_{l=1}^{q}v_l\frac{P(-s_l/b)}{1-s_lc_i/b}$
 \State $x^*(\bc_{-i})=\min\{\allin(\bc_{-i}),\enough(\bc_{-i})\}$
\EndFor
\State $\Wealth(\bc)=1+\sum_{i=1}^nc_i\,x^*(\bc_{-i})$
\State Draw $U$ uniformly on $(0,1)$, independently of the payoffs, and reject $H_0$ if $U<\alpha\Wealth(\bc)$
\end{algorithmic}
\end{algorithm}

\noindent\textbf{LOOT-Bets.}
As in the binary case, LOOT-Bets uses the smaller of the two bets:
\begin{equation}\label{eq:bet}
 \boxed{\displaystyle x^*(\bc_{-i})\triangleq\min\{\allin(\bc_{-i}),\,\enough(\bc_{-i})\}}\,.
\end{equation}
These bets are close to the multipliers of \citet{ZhuD26}, which use the largest of the other payoffs in place of $b$, as we show in Section~\ref{sec:max}. We now show that they satisfy \eqref{eq:endpoint}.

The bets on two payoffs of the same sample are easy to compare, as in the proof of Proposition~4.1 of \citet{ZhuD26}. Indeed, $P_{-i}$ and $P_{-j}$ differ only in the factors $1+tc_j$ and $1+tc_i$. So, if $c_i\ge c_j$, then $P_{-i}(t)\le P_{-j}(t)$ for $t\in[0,1/a]$ and $P_{-i}(t)\ge P_{-j}(t)$ for $t\in[-1/b,0]$. Hence, by \eqref{eq:integrals}, it holds that
\begin{equation}
\label{eq:order}
 c_i\ge c_j
 \quad\Longrightarrow\quad
 \allin(\bc_{-i})\le \allin(\bc_{-j})
 \ \text{ and }\
 \enough(\bc_{-i})\ge \enough(\bc_{-j})\,.
\end{equation}

So, if the all-in bet is the smaller one for a payoff, the same is true for all the larger payoffs, and if the just-enough bet is the smaller one for a payoff, the same is true for all the smaller payoffs. This implies that the final wealth is equal to one of its two extreme values in the following cases.
\begin{lemma}\label{lem:extreme}
Let $\bc\in[-a,b]^n$, and let $\Wealth(\bc)$ be the final wealth of LOOT-Bets.
\begin{enumerate}\setlength{\itemsep}{0pt}
 \item[(a)] If $c_j=-a$ and $\allin(\bc_{-j})\le\enough(\bc_{-j})$ for some $j$, then $\Wealth(\bc)=0$.
 \item[(b)] If $c_j=b$ and $\enough(\bc_{-j})\le\allin(\bc_{-j})$ for some $j$, then $\Wealth(\bc)=1/\alpha$.
\end{enumerate}
\end{lemma}
\begin{proof}
For (a), $c_j=-a$ implies that $c_i\ge c_j$ for every $i$. So, by \eqref{eq:order} and the assumption on $c_j$, it holds that
\[
 \allin(\bc_{-i})\le\allin(\bc_{-j})\le\enough(\bc_{-j})\le\enough(\bc_{-i})\,.
\]
Hence, the bet of LOOT-Bets on every $c_i$ is $\allin(\bc_{-i})$. By \eqref{eq:products}, the final wealth is $\prod_{i=1}^n(1+c_i/a)$, which is zero because $c_j=-a$.

For (b), $c_j=b$ implies that $c_i\le c_j$ for every $i$. So, in the same way, it holds that
\[
 \enough(\bc_{-i})\le\enough(\bc_{-j})\le\allin(\bc_{-j})\le\allin(\bc_{-i})\,.
\]
Hence, the bet of LOOT-Bets on every $c_i$ is $\enough(\bc_{-i})$. By \eqref{eq:products}, the final wealth is $1/\alpha-(1/\alpha-1)\prod_{i=1}^n(1-c_i/b)$, which is $1/\alpha$ because $c_j=b$.
\end{proof}

For any $\by\in[-a,b]^{n-1}$, one of the two bets $\allin(\by)$ and $\enough(\by)$ is not larger than the other one. So, Lemma~\ref{lem:extreme} implies \eqref{eq:endpoint}. However, we still have to show that the bets are feasible. Indeed, each of the two bets in \eqref{eq:bet} enforces only one of the two constraints, so it is not clear that their minimum enforces both. The next theorem shows that it does.

\begin{theorem}
\label{thm:bounded}
For every sample in $[-a,b]^n$ and every $\alpha\in(0,1)$:
\begin{enumerate}\setlength{\itemsep}{0pt}
 \item[(a)] the bets \eqref{eq:bet} are positive and feasible;
 \item[(b)] $\alpha\Wealth(\bc)$ is a continuous nondecreasing function of $\alpha$, which tends to $0$ as $\alpha\downarrow0$ and to $1$ as $\alpha\uparrow1$;
 \item[(c)] on payoffs in $\{-a,b\}$ the bets are the optimal bets $x^*(k)$ of Theorem~\ref{thm:binary}.
\end{enumerate}
\end{theorem}
\begin{proof}
The bets are positive because both integrals in \eqref{eq:integrals} are positive. We first prove (c). On payoffs in $\{-a,b\}$, the two bets in \eqref{eq:integrals} depend only on the number $k$ of the other payoffs equal to $b$. By \eqref{eq:products}, the final wealth of the first one is $0$ if at least one payoff is $-a$, and the one of the second one is $1/\alpha$ if at least one payoff is $b$. As shown in Section~\ref{sec:coins}, $\allin(k)$ and $\enough(k)$ are the only bets with these properties, so the two bets are equal to them, and their minimum is $x^*(k)$.

For the other parts, fix the sample and vary $\alpha$, adapting the proof of Theorem~4.2 of \citet{ZhuD26}. From \eqref{eq:wealth} and \eqref{eq:bet}, it holds that
\begin{equation}\label{eq:wealthalpha}
 \alpha\Wealth(\bc)=\alpha+\sum_{i=1}^nc_i\min\{\alpha \allin(\bc_{-i}),\,\alpha \enough(\bc_{-i})\}\,.
\end{equation}
By \eqref{eq:integrals}, $\allin(\bc_{-i})$ does not depend on $\alpha$, while $\alpha \enough(\bc_{-i})=(1-\alpha)\int_{-1/b}^0P_{-i}(t)\dd t$ is linear in $\alpha$ with derivative $-\frac{\alpha}{1-\alpha}\enough(\bc_{-i})$. So, $\alpha\Wealth(\bc)$ is a continuous and piecewise linear function of $\alpha$. It tends to $0$ as $\alpha\downarrow0$ and to $1$ as $\alpha\uparrow1$, because all the minima tend to $0$. So, if it is nondecreasing, it is also in $[0,1]$, and this proves (b) and that the bets are feasible.

To show that it is nondecreasing, let $\mathcal H\triangleq\{i:\allin(\bc_{-i})<\enough(\bc_{-i})\}$. Where the derivative exists, it is equal to $1+\sum_{i\in\mathcal H}c_i\allin(\bc_{-i})-\frac{\alpha}{1-\alpha}\sum_{i\notin\mathcal H}c_i\enough(\bc_{-i})$. By \eqref{eq:order}, if $c_i\ge c_j$ and $j\in\mathcal H$, then $i\in\mathcal H$. This means that no payoff $c_j$ with $j\notin\mathcal H$ is larger than a payoff $c_i$ with $i\in\mathcal H$, so there are only two cases.
\begin{itemize}\setlength{\itemsep}{0pt}
 \item If $c_i\ge0$ for all $i\in\mathcal H$, then $c_i\allin(\bc_{-i})\ge0\ge-\frac{\alpha}{1-\alpha}c_i\enough(\bc_{-i})$ for $i\in\mathcal H$. So, the derivative is at least $1-\frac{\alpha}{1-\alpha}\sum_{i=1}^nc_i\enough(\bc_{-i})=P(-1/b)\ge0$, by \eqref{eq:products}.
 \item Otherwise, $c_i<0$ for all $i\notin\mathcal H$, and $-\frac{\alpha}{1-\alpha}c_i\enough(\bc_{-i})\ge0\ge c_i\allin(\bc_{-i})$ for $i\notin\mathcal H$. So, the derivative is at least $1+\sum_{i=1}^nc_i\allin(\bc_{-i})=P(1/a)\ge0$, by \eqref{eq:products}.\qedhere
\end{itemize}
\end{proof}

We can now complete the proof of the characterization.
\begin{proof}[Proof of Theorem~\ref{thm:characterization}]
We have already shown that the four requirements imply \eqref{eq:endpoint}, and that at most one choice of feasible bets satisfies it at each level. So, it is enough to show that LOOT-Bets satisfies the four requirements.

By Theorem~\ref{thm:bounded}, the bets are feasible and they satisfy (i) and (iii). They have exact size because they are feasible, and they satisfy \eqref{eq:endpoint}, so Lemma~\ref{lem:endpoint} implies (ii). For (iv), let $\widetilde c_1,\ldots,\widetilde c_n$ be mean-preserving spreads of the payoffs in $[-a,b]$, such that the pairs $(c_i,\widetilde c_i)$ are independent. The functions $\allin$ and $\enough$ are multi-affine and the $\widetilde c_j$ are independent given $\bc$, so $\E[\allin(\widetilde\bc_{-i})\mid\bc]=\allin(\bc_{-i})$ and $\E[\enough(\widetilde\bc_{-i})\mid\bc]=\enough(\bc_{-i})$. The minimum is concave, so by Jensen's inequality it holds that
\begin{equation}\label{eq:rounding}
 x^*(\bc_{-i})=\min\{\E[\allin(\widetilde\bc_{-i})\mid\bc],\,\E[\enough(\widetilde\bc_{-i})\mid\bc]\}\ge\E[x^*(\widetilde\bc_{-i})\mid\bc]\,.
\end{equation}
Hence, the expected bets on the original payoffs are at least the ones on the spreads. The mean $\theta$ is the same, so by \eqref{eq:power} the same is true for the power if $\theta>0$.
\end{proof}
The proof of (iv) does not use that the payoffs have the same distribution, so it is true for any independent payoffs with a common positive mean.

The bets are positive, so by \eqref{eq:power} LOOT-Bets rejects with probability at most $\alpha$ for any $\theta\le0$. Hence, it is also a level-$\alpha$ test for the null hypothesis $\theta\le0$.

\noindent\textbf{Computing LOOT-Bets.}
LOOT-Bets can be computed exactly. Each $P_{-i}$ is a polynomial of degree $n-1$, so Gauss--Legendre quadrature with $\lceil n/2\rceil$ nodes on $[0,1/a]$ and on $[-1/b,0]$ computes the integrals in \eqref{eq:integrals} exactly. Moreover, inside both intervals it holds that $P_{-i}(t)=P(t)/(1+tc_i)$, so one evaluation of $P$ at a point serves all the $n$ integrals. The complete procedure is in Algorithm~\ref{alg:loop}, and it costs $O(n^2)$ operations. In Appendix~\ref{app:fast}, I describe a faster implementation that costs $O(n)$ operations.

\noindent\textbf{What leave-one-out bets add.}
The final wealths in \eqref{eq:products} can be obtained with sequential bets too, in any order (Appendix~\ref{app:affine}). So, one might wonder if sequential bets are enough to design a symmetric test. The next proposition shows that, if the final wealth must be the same in every order, this is true only for binary payoffs. Here, a \emph{sequential rule} is a list of bounded measurable functions $f_1,\ldots,f_n$: if $y_1,\ldots,y_n$ are the payoffs in a given order, the rule bets $f_j(y_1,\ldots,y_{j-1})$ on $y_j$.

\begin{proposition}\label{prop:affine}
Let $W\colon[-a,b]^n\to\mathbb R$ be a bounded, measurable, and symmetric function. Then, there is a sequential rule with final wealth $W(\bc)$ in every order if and only if $W$ is affine in each payoff and $W(0,\ldots,0)=1$.
\end{proposition}
The proof is in Appendix~\ref{app:affine}. By Corollary~\ref{cor:exact}, leave-one-out bets give instead all the symmetric tests with exact size, so they remove exactly the restriction to be affine in each payoff. If the payoffs are in $\{-a,b\}$, there is no restriction to remove, because any function of a payoff with two values is affine. Instead, for payoffs in $[-a,b]$ the final wealth of LOOT-Bets is not affine in general.

\section{Unknown upper bound: randomizing the test of Zhu and Duchi}\label{sec:max}

LOOT-Bets needs the upper bound $b$, and a loose upper bound costs power. In this section, we consider payoffs that are only known to be at least $-a$. This is the setting of \citet{ZhuD26}, and we show that their multipliers, used as bets, give a randomized test that improves their test based on the p-value $T_{\mathrm{bin}+}$, defined below.

Define $M\triangleq\max_jc_j$ and $M_{-i}\triangleq\max_{j\ne i}c_j$. The multipliers of \citeauthor{ZhuD26}, written in the notation of this paper, are the bets
\begin{equation}\label{eq:empmax}
 x^{\max}(\bc_{-i})\triangleq\min\left\{\allin(\bc_{-i}),\ (1/\alpha-1)\int_{-1/M_{-i}}^0P_{-i}(t)\dd t\right\},
\end{equation}
where the second term is $+\infty$ if $M_{-i}\le0$, as we show in Appendix~\ref{app:maxadm}. So, they are the bets of LOOT-Bets with the largest of the other payoffs in place of $b$. Denote by $\Wealth^{\max}(\bc)$ their final wealth. These are still leave-one-out bets, because $M_{-i}$ does not depend on $c_i$. However, the wealth can be larger than $1/\alpha$. This can happen only if the largest payoff is unique: in this case, the bet on it uses a smaller upper bound, $M_{-i}<M$, so it can win too much.

\citeauthor{ZhuD26} use these multipliers only to prove that their p-value is valid. In our notation, if $M>0$ and $c_j=M$, it is
\begin{equation}\label{eq:pvalue}
 T_{\mathrm{bin}+}(\bc)\triangleq\frac{\int_{-1/M}^0P_{-j}(t)\dd t}{\int_{-1/M}^{1/a}P_{-j}(t)\dd t},
\end{equation}
while $T_{\mathrm{bin}+}(\bc)\triangleq1$ if $M\le0$. Their test rejects if $T_{\mathrm{bin}+}(\bc)\le\alpha$. Here, instead, the final wealth itself gives the rejection probability. The next proposition shows that the two tests reject with probability $1$ on the same samples, so ours is their test with a randomization on the other samples. Hence, we call it the \emph{randomized test of \citeauthor{ZhuD26}}, and we denote it by ZD-rand. The proposition also compares it with LOOT-Bets. The proof is in Appendix~\ref{app:maxadm}.

\begin{proposition}\label{prop:empmax}
Suppose only that $c_i\ge-a$ for every $i$.
\begin{enumerate}\setlength{\itemsep}{0pt}
 \item[(a)] $\Wealth^{\max}(\bc)\ge0$ on every sample. If $M\le0$, it equals $\prod_j(1+c_j/a)\le1$. If $M>0$, it is at least the wealth of LOOT-Bets with the bound $b=M$, which lies in $[0,1/\alpha]$.
 \item[(b)] If $\E[c_i\mid\bc_{-i}]\le0$ for every $i$, in particular if the payoffs are independent with means at most zero, rejecting when $U<\alpha\Wealth^{\max}(\bc)$ has level $\alpha$.
 \item[(c)] If $M>0$, the rejection probability $\min\{1,\alpha\Wealth^{\max}(\bc)\}$ of this test is equal to the one of LOOT-Bets with the bound $b=M$.
 \item[(d)] This test rejects with probability $1$ if and only if $T_{\mathrm{bin}+}(\bc)\le\alpha$, that is, exactly when the test of \citeauthor{ZhuD26} rejects.
\end{enumerate}
\end{proposition}

By part (c), ZD-rand is LOOT-Bets where the upper bound is replaced by the largest payoff, even if this payoff depends on the whole sample. So, it can be computed with Algorithm~\ref{alg:loop} if $M>0$, and with the product in part (a) if $M\le0$.

By Corollary~\ref{cor:exact}(b), the size of ZD-rand cannot be exactly $\alpha$ for all the distributions in $H_0$. Indeed, the wealth above $1/\alpha$ is wasted, so the size is smaller than $\alpha$ when this happens with positive probability. In the next section, we show that this wealth cannot be recovered.

\section{Optimality}\label{sec:optimality}

On binary data, LOOT-Bets is the uniformly most powerful test (Theorem~\ref{thm:binary}). As in most nonparametric problems, such a test does not exist in general for payoffs in $[-a,b]$. So, in this section we prove two weaker optimality properties of LOOT-Bets: best worst-case power, and admissibility. Then, we show that ZD-rand is admissible too, and we use it to combine e-values.

\noindent\textbf{The best worst-case power.}
Let's now prove that LOOT-Bets has the best worst-case power.
\begin{theorem}
\label{thm:maximin}
Fix $0<\theta<b$. For any independent payoffs in $[-a,b]$ with common mean $\theta$, the power of LOOT-Bets is at least the one of the randomized binomial test of Theorem~\ref{thm:binary} on i.i.d.\ payoffs in $\{-a,b\}$ with the same mean. Hence, among all level-$\alpha$ tests of $H_0$, LOOT-Bets has the largest worst-case power over these payoffs.
\end{theorem}
\begin{proof}
We use again the random rounding of \citet[Section~2]{schlag2008}, independently for each payoff. The rounded payoffs are mean-preserving spreads of the original ones, and they are i.i.d.\ on $\{-a,b\}$ with mean $\theta$. So, by \eqref{eq:rounding} and \eqref{eq:power}, the power on the original payoffs is at least the one on the rounded payoffs. On the rounded payoffs, LOOT-Bets is the randomized binomial test by Theorem~\ref{thm:bounded}(c), and this proves the first claim.

The second claim follows from the first one, because by Theorem~\ref{thm:binary} no level-$\alpha$ test has a larger power on i.i.d.\ payoffs in $\{-a,b\}$ with mean $\theta$.
\end{proof}
The inequality in \eqref{eq:rounding} is strict if, given $\bc$, the difference $\allin(\widetilde\bc_{-i})-\enough(\widetilde\bc_{-i})$ can be both positive and negative, so LOOT-Bets can use the spread of the data that rounding discards.

\noindent\textbf{Admissibility.}
By Theorem~\ref{thm:characterization}, LOOT-Bets is admissible for i.i.d.\ payoffs. The next theorem shows that this is true even when considering only the alternatives with a given mean, and also for payoffs with different distributions.
\begin{theorem}
\label{thm:admissible}
Fix $0<\theta<b$. If a level-$\alpha$ test of $H_0$ has at least the same power as LOOT-Bets for any i.i.d.\ payoffs in $[-a,b]$ with mean $\theta$, then it has the same power as LOOT-Bets for all of them. The same is true if we consider independent payoffs with common mean $\theta$ in place of the i.i.d.\ ones. In particular, LOOT-Bets is admissible.
\end{theorem}
The proof is in Appendix~\ref{app:undominated}, and it uses Lemma~\ref{lem:endpoint}.

\noindent\textbf{Unknown upper bound.}
ZD-rand does not have the guarantee of Theorem~\ref{thm:maximin}. Indeed, if its size is smaller than $\alpha$ for some payoffs with mean $0$, its power is smaller than $\alpha$ too for similar payoffs with a small enough mean $\theta>0$, while the one of LOOT-Bets is always at least $\alpha$. However, it cannot be improved either.
\begin{theorem}\label{thm:maxadm}
Fix $\theta>0$, and consider the null hypothesis that the payoffs are independent in $[-a,\infty)$ with mean $0$. If a level-$\alpha$ test has at least the same power as ZD-rand for any independent payoffs in $[-a,\infty)$ with common mean $\theta$, then it has the same power as ZD-rand for all of them. In particular, ZD-rand is admissible.
\end{theorem}
The proof is in Appendix~\ref{app:maxadm}. The theorem considers payoffs with different distributions, while in Theorem~\ref{thm:admissible} the i.i.d.\ ones are enough, and I do not know if the same is true here. The original test based on $T_{\mathrm{bin}+}$ is not admissible, because ZD-rand always rejects when it does, and it has a larger power whenever its rejection probability is strictly between $0$ and $1$ with positive probability.

The proof also shows that no level-$\alpha$ test can reject with at least the same probability as ZD-rand on every sample, and with a larger one on some of them. Indeed, such a test has at least the same power, and in this case we prove that the average of its rejection probability over all the orders of the sample is equal to the rejection probability of ZD-rand. Hence, the two probabilities are equal on every sample.

\noindent\textbf{Combining e-values.}
The variables $z_i\triangleq1+c_i/a$ are nonnegative, and under the null hypothesis they have mean $1$. So, they are independent e-values, and ZD-rand is a method to combine them in a single test. The problem of combining independent e-values in this way was introduced by \citet{vovkWang2021} and studied by \citet{ming2026}, who define the admissibility by comparing the tests on every sample. So, the observation above gives the following result.

\begin{corollary}\label{cor:evalues}
Let $\phi(\bz)$ be the rejection probability of a test with level $\alpha$ for any independent nonnegative variables $z_1,\ldots,z_n$ with means at most $1$. Suppose that $\phi(\bz)$ is at least the rejection probability of ZD-rand with $a=1$ and $c_i=z_i-1$, for every $\bz\in[0,\infty)^n$. Then, the two probabilities are equal for every $\bz$.
\end{corollary}
This does not mean that ZD-rand is better than any other method. For example, for the e-values $2$ and $3$ the p-value of \citet{gaffke2005} is $1/6$, while $T_{\mathrm{bin}+}$ is $1/5$.

\section{Confidence intervals for the mean of a bounded random variable}
\label{sec:ci}

Now, we use LOOT-Bets to construct confidence intervals for the mean of a bounded random variable.

Let $X_1,\ldots,X_n$ be independent in $[0,1]$ with common mean $\mu$. To test a candidate mean $m\in(0,1)$ against larger means, the bets are on $c_i=X_i-m$, so that $a=m$ and $b=1-m$. With a small abuse of notation, denote by $\psi_\alpha(m)$ the probability, given the data, that LOOT-Bets at level $\alpha$ rejects the candidate $m$, that is,
\[
 \psi_\alpha(m)\triangleq\alpha\Wealth(X_1-m,\ldots,X_n-m)\,.
\]
Draw $U$ uniformly on $(0,1)$, independently of the data, and use this \emph{same draw} for all the candidates and both endpoints. For $0<\delta<1$, define
\begin{equation}
\label{eq:loop-interval}
 Q_\alpha\triangleq\inf\{m\in(0,1)\colon\psi_\alpha(m)\le U\},
 \qquad\mathcal I_\delta\triangleq[Q_{\delta/2},\,Q_{1-\delta/2}],
\end{equation}
with $\inf\varnothing=1$. The lower endpoint is the first candidate that is not rejected by the test at level $\delta/2$. The upper endpoint uses the same test at level $1-\delta/2$, because not rejecting at level $1-\delta/2$ has probability $\delta/2$ at the true mean, so it is evidence for smaller means.

The next proposition shows that $\psi_\alpha(m)$ decreases with $m$, even if changing $m$ changes all the bets. Hence, the endpoints can be computed by bisection. The proof is in Appendix~\ref{app:monotone}.

\begin{proposition}\label{prop:monotone}
For fixed data in $[0,1]^n$ and fixed $\alpha\in(0,1)$, $\psi_\alpha(m)$ is a continuous nonincreasing function of $m\in(0,1)$.
\end{proposition}

The next theorem shows that the interval has \emph{exact} coverage for any sample size.

\begin{theorem}\label{thm:coverage}
Let $X_1,\ldots,X_n$ be independent in $[0,1]$ with common mean $\mu$, and let $U$ be uniform on $(0,1)$ and independent of the data. Then $Q_{\delta/2}\le Q_{1-\delta/2}$. If $0<\mu<1$, each endpoint of $\mathcal I_\delta$ misses $\mu$ on its side with probability exactly $\delta/2$, so $\Pr\{\mu\in\mathcal I_\delta\}=1-\delta$. If $\mu\in\{0,1\}$, then $\Pr\{\mu\in\mathcal I_\delta\}=1-\delta/2$.
\end{theorem}
\begin{proof}
By Theorem~\ref{thm:bounded}(b), $\psi_\alpha(m)$ is nondecreasing in $\alpha$, so the set in the definition of $Q_{1-\delta/2}$ is contained in the one of $Q_{\delta/2}$. Hence, $Q_{\delta/2}\le Q_{1-\delta/2}$.

Let $0<\mu<1$. By Proposition~\ref{prop:monotone}, $\psi_\alpha(m)$ is continuous and nonincreasing in $m$, so it holds that $Q_\alpha>\mu$ if and only if $U<\psi_\alpha(\mu)$. The bets are feasible, so $\psi_\alpha(\mu)\in[0,1]$ and this event has probability $\E[\psi_\alpha(\mu)]$. This is equal to $\alpha$, because at the true mean the expected wealth is $1$. Moreover, $Q_\alpha=\mu$ implies $U=\psi_\alpha(\mu)$, which has probability zero. So, the lower endpoint is larger than $\mu$ with probability $\delta/2$, and the upper one is smaller than $\mu$ with probability $1-(1-\delta/2)=\delta/2$. These two events are disjoint, because the endpoints are ordered. The case $\mu\in\{0,1\}$ is in Appendix~\ref{app:monotone}.
\end{proof}

The interval $\mathcal I_\delta$ can be seen as a generalization of the randomized Clopper--Pearson interval of \citet{stevens1950} to bounded observations. Indeed, on binary data LOOT-Bets is the randomized binomial test (Theorems~\ref{thm:binary} and~\ref{thm:bounded}(c)), whose inversion gives exactly that interval.

The randomization is essential: if the test rejected only when the wealth is $1/\alpha$, it would never reject any candidate when all the observations are strictly smaller than $1$, as shown in Appendix~\ref{app:monotone}. There, we also show that the interval can be a single point, with a small probability.

If the upper bound is unknown, ZD-rand gives in the same way a lower confidence bound. For observations in $[0,1]$, the same bound calculated on $1-X_1,\ldots,1-X_n$ gives an upper one, and so a two-sided interval (Appendix~\ref{app:maxadm}). It has coverage at least $1-\delta$, but the coverage is not exact and the interval can be empty.

\noindent\textbf{Asymptotic width.}
We now show that the width of the interval is asymptotically the best possible one. The reason is that, for large $n$, the bets on all the $c_i$ switch from $\enough(\bc_{-i})$ to $\allin(\bc_{-i})$ at about the same candidate, where a normal tail probability crosses $\alpha$. So, by \eqref{eq:products}, $\psi_\alpha(m)$ drops from almost $1$ to almost $0$ around this point, and the endpoint must be close to it for almost any value of $U$.

\begin{theorem}\label{thm:width}
Let $X_i\in[0,1]$ be i.i.d.\ with mean $\mu\in(0,1)$ and variance $\sigma^2>0$. Define $\bar X_n\triangleq n^{-1}\sum_iX_i$ and fix $\alpha,\delta\in(0,1)$. Denote by $\Phi$ the standard normal distribution function. Then, almost surely, even if a new $U$ is drawn for each $n$, the endpoints and the width satisfy
\begin{equation}\label{eq:width}
 Q_\alpha=\bar X_n+\frac{\sigma}{\sqrt n}\Phi^{-1}(\alpha)+o(n^{-1/2}),
 \qquad\sqrt n\,|\mathcal I_\delta|\to2\sigma\Phi^{-1}(1-\delta/2)\,.
\end{equation}
\end{theorem}
The proof is in Appendix~\ref{app:monotone}, and it adapts the expansion of \citet[Section~6.2]{ZhuD26}. The constant in \eqref{eq:width} is the best possible one. Indeed, \citet[Theorem~2.1]{romanoWolf2000} proved that no interval with coverage at least $1-\delta$ at every sample size, for every law on $[0,1]$, can have a smaller one. They consider intervals that depend only on the data, and in Appendix~\ref{app:monotone} we show that the same is true with randomization.

The theorem also implies that LOOT-Bets and the one-sided $z$-test that knows $\sigma$ take the same decision on the true mean with probability tending to 1, so for large $n$ the random draw rarely matters (Appendix~\ref{app:monotone}).

In Theorem~\ref{thm:width} the level is fixed. In Appendix~\ref{app:regimes}, we show that the interval is still asymptotically optimal if the probability of error goes to zero with $n$, in the same two regimes in which \citet{ming2026} proved the optimality of the interval of \citet{gaffke2005}.

\section{Experiments}\label{sec:numerics}

The results of Section~\ref{sec:ci} characterize the width only asymptotically. Hence, in this section I compare LOOT-Bets and ZD-rand with other methods at finite sample sizes.

\noindent\textbf{Baselines and setup.}
I compare LOOT-Bets and ZD-rand with three other methods, all in their randomized versions: STaR-Bets~\citep{VoracekO25}, the Gaussian-efficient bets of \citet{MartinezR26}, denoted by GE-betting, and the method of \citet{gaffke2005}, rediscovered by \citet{learnedMillerThomas2020} and proved to be valid by \citet{vlassis2026}. The first two are sequential betting algorithms, and they reject when the final wealth is at least $U/\alpha$, while for Gaffke's method I use the randomization of \citet[Section~3.3]{ming2026}. I also consider the original test of \citet{ZhuD26} based on $T_{\mathrm{bin}+}$, which does not use $U$. The code is available at \url{https://github.com/bremen79/LOOT-Bets}.

For each method I calculated the one-sided lower confidence bound at level $1-\alpha=0.95$. All the methods used the same samples and the same $U$. I considered nine laws: Bernoulli with mean $0.1$, $0.5$ and $0.9$, Uniform$(0,1)$, Beta$(0.5,0.5)$, Beta$(2,8)$, Beta$(8,2)$, Beta$(20,20)$ and a three-point law, which puts probabilities $0.1$, $0.8$ and $0.1$ on $0$, $1/2$ and $1$. For each law, I drew $2000$ samples for $n\in\{10,30,100\}$ and $1000$ samples for $n=1000$. Hence, there are $36$ settings.

\begin{figure}[t]
\centering
\includegraphics[width=\textwidth]{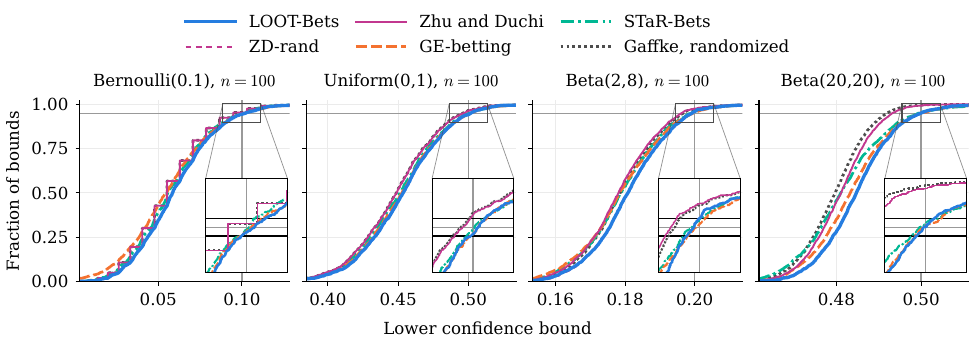}
\caption{Empirical CDFs of the $95\%$ lower confidence bounds for $n=100$, over $2000$ samples. The curve of ZD-rand is almost completely hidden by the one of LOOT-Bets. The vertical line is the true mean, and the height of a curve there is the empirical coverage of the method. The boxes zoom in around the level $0.95$, and their black lines are two standard errors above and below it. Among curves with the right coverage, the ones further to the right correspond to tighter bounds.}
\label{fig:cdf}
\end{figure}

\begin{figure}[!t]
\centering
\includegraphics[width=\textwidth]{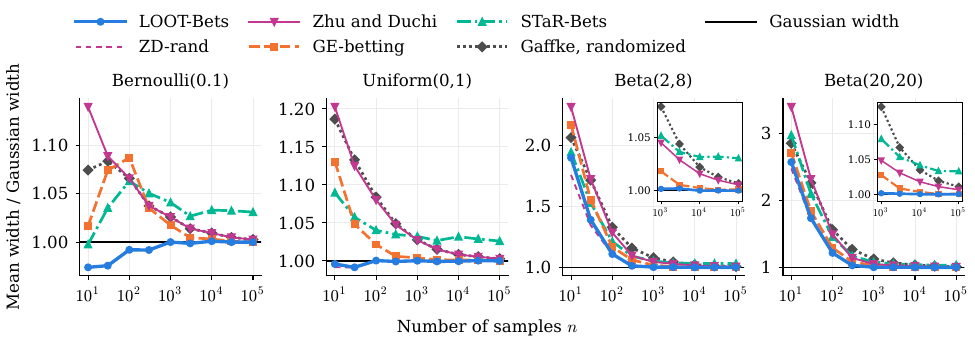}
\caption{Mean width of the two-sided $95\%$ intervals, divided by the Gaussian width $2\cdot1.96\,\sigma/\sqrt n$. Lower is better. The boxes zoom in on $n\ge1000$. The curve of ZD-rand is visible only where it is different from the one of LOOT-Bets. I used $1000$ repetitions for $n\le100$, $500$ for $n=300$ and $n=1000$, and $200$ for $n\ge3000$.}
\label{fig:width}
\end{figure}

\noindent\textbf{Comparison of the lower bounds.}
Following \citet{VoracekO25}, in Figure~\ref{fig:cdf} I show the empirical Cumulative Distribution Function (CDF) of the lower bounds, because it separates the validity of a method from the tightness of its bounds. The results for all the laws and sample sizes are in Appendix~\ref{app:cdf}.

Among LOOT-Bets, GE-betting, STaR-Bets and Gaffke's method, LOOT-Bets is the winning one in $35$ settings out of $36$, where the winner is the method with the smallest average difference between the true mean and the lower bound. The only exception is Beta$(2,8)$ with $n=10$, where Gaffke's method wins and STaR-Bets is second. At $n=100$, the average difference is larger than the one of LOOT-Bets by $1\%$ to $11\%$ for GE-betting and by $4\%$ to $21\%$ for STaR-Bets. LOOT-Bets, GE-betting and STaR-Bets have empirical coverage between $0.94$ and $0.97$ in all the settings, so they differ only in how tight their bounds are.

\noindent\textbf{Width and coverage of the intervals.}
I also computed the two-sided $95\%$ intervals, for seven laws and nine sample sizes, that is, in $63$ settings. For the other methods, the two endpoints are one-sided bounds at level $0.975$, calculated with the same $U$, except for ZD-rand that uses $U$ and $1-U$ as in Appendix~\ref{app:maxadm}. In Figure~\ref{fig:width}, I show their mean width divided by the Gaussian width $2\cdot1.96\,\sigma/\sqrt n$. The ratio can be smaller than $1$, because the Gaussian width is the best possible one only asymptotically. LOOT-Bets has a smaller mean width than the three randomized methods in all the settings, and it is within $0.5\%$ of the Gaussian width already at $n=1000$, where the interval of Gaffke is still wider by $1.6\%$ to $12.3\%$. The difference from GE-betting is at most $0.8\%$ for $n\ge3000$, while STaR-Bets is still wider by about $3\%$ at $n=10^5$. The empirical coverage of LOOT-Bets is between $0.94$ and $0.97$ for $n\le1000$. More details are in Appendix~\ref{app:cdf}.

\noindent\textbf{Unknown upper bound and randomization.}
ZD-rand and the original test of \citeauthor{ZhuD26} do not know the upper bound on the observations. We need it only to construct their two-sided intervals, because the upper endpoint uses the observations $1-X_i$. For $n=10$, the intervals of ZD-rand are narrower than the ones of LOOT-Bets by up to $7.4\%$, and the largest gains are for the laws whose samples are far from at least one of the two endpoints. The difference is at most $3.3\%$ for $n=30$ and $0.3\%$ for $n=100$, and for $n\ge300$ the two methods gave the same intervals, up to a relative difference of $10^{-4}$. The gain is larger for the lower bounds, up to $30\%$ for $n=10$. Moreover, ZD-rand is better than the three randomized methods in all the settings, for both the lower bounds and the intervals. The price is that its interval can be empty, which happened in at most $0.9\%$ of the samples in each setting.

The original test rejects exactly when ZD-rand rejects with probability $1$, so comparing the two shows the effect of the randomization. Without it, the intervals are wider than the ones of LOOT-Bets by $11\%$ to $32\%$ for $n=10$, by $2\%$ to $5\%$ for $n=1000$, and by $0.2\%$ to $0.6\%$ for $n=10^5$ (Appendix~\ref{app:cdf}).

\section{Conclusion}
\label{sec:conclusion}

I have studied how to bet when all the observations are available at once. The leave-one-out bets give all the symmetric tests with exact size, so the problem is how to bet as much as possible. With a known upper bound, a variant of the multipliers of \citet{ZhuD26} gives LOOT-Bets, which has exact size and the best worst-case power, it is admissible, and it can be inverted into an interval with exact coverage. Without a known upper bound the size cannot be exact, but ZD-rand is still admissible.

\noindent\textbf{Limitations.}
The main limitation of my approach is that the decision depends on an independent uniform draw. So, two people can obtain different intervals from the same data, and the coverage is an average over both the data and the draw. This matters mainly for small samples (Appendix~\ref{app:cdf}), but it is not easy to avoid, as discussed in Section~\ref{sec:ci}. The test of \citet{ZhuD26} is a deterministic alternative, at the cost of a smaller power. Finding a deterministic test that loses as little as possible is an interesting direction for future work. It is also open if ZD-rand is admissible when the tests are compared only on i.i.d.\ observations.

\section*{Acknowledgments}
The author acknowledges the use of GPT 6.3 and Claude 5.6 for assistance with proofs and code. The author
has checked all details for correctness and takes full responsibility for the content of this paper.

\bibliographystyle{abbrvnat_nolinks}
\bibliography{learning}

\appendix

\section{Comparison with sequential rules}
\label{app:affine}

In this section, we compare the leave-one-out bets with the sequential ones. First, we show that the bets in \eqref{eq:integrals} are the averages of two sequential rules. Then, we prove Proposition~\ref{prop:affine}.

\noindent\textbf{Two sequential rules.}
Suppose that we see the payoffs one at a time, in a given order, and we bet on each of them knowing only the previous ones. Denote by $\Wealth_j$ the wealth after $j$ payoffs, with $\Wealth_0=1$. The first rule is \emph{all-in}: it bets $\Wealth_j/a$, so that the worst payoff $-a$ gives exactly zero wealth. The second one is the \emph{just-enough rule}: it bets $(1/\alpha-\Wealth_j)/b$, so that the best payoff $b$ gives exactly the wealth $1/\alpha$. The just-enough rule can have a negative wealth, but this is harmless, because we use this rule only to interpret the just-enough bets.

\noindent\textbf{The averaged bets in closed form.}
Given that the order of the sample carries no information, we average the bet on each payoff over all the $n!$ orders. In a given order, the all-in rule bets $\frac1a\prod_{j\text{ before }i}(1+c_j/a)$ on $c_i$. To average over the orders, give to each payoff an independent arrival time, uniform on $(0,1)$, as in the multilinear extension of \citet{owen1972}. In this way, all the orders are equally likely. If $c_i$ arrives at time $u$, any other payoff $c_j$ arrives before it with probability $u$, independently of the others. Hence, the average bet of all-in on $c_i$ is
\[
 \frac1a\int_0^1\prod_{j\ne i}\left(u\left(1+\frac{c_j}{a}\right)+1-u\right)\dd u
 =\frac1a\int_0^1\prod_{j\ne i}\left(1+\frac{uc_j}{a}\right)\dd u
 =\int_0^{1/a}\prod_{j\ne i}(1+tc_j)\dd t\,.
\]
In the same way, the just-enough rule bets $\frac{1/\alpha-1}{b}\prod_{j\text{ before }i}(1-c_j/b)$ on $c_i$, and the change of variable is $t=-u/b$. So, the averages of the two rules are the two bets in \eqref{eq:integrals}. The final wealths of the two rules are the ones in \eqref{eq:products}, in any order.

\noindent\textbf{Sequential rules with the same final wealth in every order.}
We now prove the proposition.
\begin{proof}[Proof of Proposition~\ref{prop:affine}]
Suppose that there is such a rule. Its last bet does not depend on the last payoff, so $W$ is affine in the last payoff. Since $W$ is symmetric, it is affine in each payoff. Moreover, if all the payoffs are $0$, the final wealth is the initial one, that is, $1$.

Now, assume that $W$ is affine in each payoff and $W(0,\ldots,0)=1$. For $j=0,\ldots,n$, define $W_j(y_1,\ldots,y_j)\triangleq W(y_1,\ldots,y_j,0,\ldots,0)$. This function is affine in $y_j$ and it is equal to $W_{j-1}(y_1,\ldots,y_{j-1})$ for $y_j=0$. Hence, it holds that
\[
 W_j(y_1,\ldots,y_j)=W_{j-1}(y_1,\ldots,y_{j-1})+y_j\,f_j(y_1,\ldots,y_{j-1}),
\]
where $f_j(y_1,\ldots,y_{j-1})\triangleq(W_j(y_1,\ldots,y_{j-1},b)-W_{j-1}(y_1,\ldots,y_{j-1}))/b$. So, $W_j$ is the wealth after $j$ payoffs of the rule $f_1,\ldots,f_n$, and its final wealth is $W(y_1,\ldots,y_n)=W(\bc)$.
\end{proof}

The second part of the proof is similar to a construction of \citet{ordentlichCover1998} for investing in two stocks. The class of sequential rules is even smaller if the wealth must be nonnegative and symmetric after any number of payoffs, without fixing $n$: \citet[pages~85--87]{ville1939} proved that for coin tosses the only rules of this kind are the averages of constant bets, as pointed out by \citet{OrabonaJ21}.

\section{Continuity of the rejection probability}\label{app:continuity}

In this section, we prove the continuity that we used in Section~\ref{sec:bounded}. The idea is to add noise only to a small fraction of the payoffs.
\begin{lemma}\label{lem:continuity}
Let $\psi(\bc)$ be the rejection probability of the test given by some feasible bets at a fixed level $\alpha$, and suppose that it satisfies (ii) and (iv) of Theorem~\ref{thm:characterization}. Then, $\psi$ is continuous in each payoff on $[-a,b]$, if the other payoffs are fixed.
\end{lemma}
\begin{proof}
For a distribution $F$ on $[-a,b]$ with positive mean, let $c_2,\ldots,c_n$ be i.i.d.\ with distribution $F$, and define
\[
 g_F(c)\triangleq\E[\psi(c,c_2,\ldots,c_n)]\,.
\]
We first show that $g_F$ is continuous inside $[-a,b]$, then that the same is true for $\psi$, and finally that there are no jumps at $-a$ and $b$.

\emph{The function $g_F$ is concave.}
Let $c=\lambda y+(1-\lambda)z$, where $y,z\in[-a,b]$ and $\lambda\in[0,1]$. Consider i.i.d.\ payoffs that have distribution $F$ with probability $1-\varepsilon$, and that are equal to $c$ otherwise. If we replace the value $c$ with $y$ with probability $\lambda$ and with $z$ with probability $1-\lambda$, independently for each payoff, we obtain a mean-preserving spread. If $\varepsilon$ is small enough, the mean is positive. So, by (iv) the power does not increase. The two powers are equal if none of the payoffs is replaced, exactly one payoff is replaced with probability $n\varepsilon(1-\varepsilon)^{n-1}$, and at least two with probability of order $\varepsilon^2$. Hence, using the symmetry of $\psi$, the difference between the two powers is
\[
 n\varepsilon(1-\varepsilon)^{n-1}\left(g_F(c)-\lambda g_F(y)-(1-\lambda)g_F(z)\right)+O(\varepsilon^2)\ge0\,.
\]
Dividing by $\varepsilon$ and taking the limit for $\varepsilon\to0$, we obtain that $g_F$ is concave. So, it is continuous in $(-a,b)$, and it has limits at $-a$ and at $b$ that are at least its values in these points.

\emph{From $g_F$ to $\psi$.}
Fix $\by\in[-a,b]^{n-1}$, and let $z_1,\ldots,z_s$ be the distinct values in $\by$ together with $-a$ and $b$. If $F$ gives probabilities $p_1,\ldots,p_s$ to these values, it holds that
\[
 g_F(c)=\sum_{r_1+\cdots+r_s=n-1}\frac{(n-1)!}{r_1!\cdots r_s!}\,p_1^{r_1}\cdots p_s^{r_s}\,\psi(c,\by_{\boldsymbol r}),
\]
where $\by_{\boldsymbol r}$ contains $r_j$ payoffs equal to $z_j$, for $j=1,\ldots,s$. For each $c$, this is a homogeneous polynomial in $p_1,\ldots,p_s$. A homogeneous polynomial that is $0$ for all the positive probabilities $p_1,\ldots,p_s$ that give a positive mean is also $0$ on all their positive multiples, which are an open set, so all its coefficients are $0$. This means that its coefficients are linear combinations of its values for a finite number of these $F$, where the weights do not depend on $c$. Hence, $\psi(c,\by)$ is a linear combination of a finite number of functions $g_F(c)$, where each $F$ gives positive probability to $-a$ and $b$. So, $\psi(c,\by)$ is continuous for $c\in(-a,b)$, and it has limits at $-a$ and at $b$.

\emph{No jumps at $-a$ and $b$.}
For $\rho\in(0,1)$, choose one of the payoffs uniformly at random, multiply it by $\rho$, and use the test $\psi$ on the new payoffs. Given the choice, the new payoffs are independent, and under the null hypothesis they still have mean $0$. So, for each choice this test rejects with probability $\alpha$, because the bets are feasible, and the same is true on average over the choices. Now, let $\rho\to1$. The rejection probability given the sample has a limit, because the limits of $\psi$ exist. So, by the bounded convergence theorem, the limit is the rejection probability of a level-$\alpha$ test. By the symmetry of $\psi$, for i.i.d.\ payoffs with distribution $F$ and positive mean its power is
\[
 \E\left[\lim_{\rho\to1}g_F(\rho c_1)\right]\ge\E[g_F(c_1)]=\E[\psi(c_1,\ldots,c_n)],
\]
where $c_1$ has distribution $F$, and the inequality is true because the limits of $g_F$ are at least its values. By (ii), $\psi$ is admissible, so the two powers are equal for every $F$. Hence, if $F$ gives positive probability to $-a$ and $b$, $g_F$ is continuous at these points too. We have shown that $\psi(c,\by)$ is a linear combination of functions $g_F(c)$ of this kind, so it is continuous on $[-a,b]$.
\end{proof}

\section{Proofs for the admissibility}\label{app:undominated}

In this section, we prove Lemma~\ref{lem:endpoint} and Theorem~\ref{thm:admissible}.

We need the \citet{neyman1933} lemma for the binomial distribution, in the following form.
\begin{lemma}\label{lem:np}
Let $B>0$, $\theta\in(0,B)$, and $N\ge0$. For $\theta'\in\{0,\theta\}$, denote by $\E_{\theta'}$ the expectation when $K$ is binomial with parameters $N$ and $(a+\theta')/(a+B)$. Let $\phi,\psi\colon\{0,\ldots,N\}\to[0,1]$, and assume that $\psi(k)>0$ implies $\psi(k+1)=1$ for any $k<N$. If $\E_0[\phi(K)]\le\E_0[\psi(K)]$ and $\E_\theta[\phi(K)]\ge\E_\theta[\psi(K)]$, then $\phi=\psi$.
\end{lemma}
\begin{proof}
By the assumption on $\psi$, there is $k^*\in\{0,\ldots,N\}$ such that
\begin{equation}\label{eq:threshold}
 \psi(k)=0\ \text{ for }k<k^*,
 \qquad
 \psi(k)=1\ \text{ for }k>k^*\,.
\end{equation}
Define $h(k)\triangleq\phi(k)-\psi(k)$, so $h(k)\ge0$ for $k<k^*$ and $h(k)\le0$ for $k>k^*$. The likelihood ratio $\rho(k)\triangleq\Pr_\theta\{K=k\}/\Pr_0\{K=k\}$ is strictly increasing in $k$. Hence, it holds that
\[
 0\le\E_\theta[h(K)]-\rho(k^*)\E_0[h(K)]=\sum_{k=0}^N\Pr_0\{K=k\}(\rho(k)-\rho(k^*))h(k)\le0,
\]
because all the terms of the sum are at most zero. So, they are all equal to zero, that is, $h(k)=0$ for $k\ne k^*$. Then, the two expectations of $h(K)$ have the same sign as $h(k^*)$, so $h(k^*)=0$ too.
\end{proof}

\begin{proof}[Proof of Lemma~\ref{lem:endpoint}]
Denote by $\phi(\bc)$ the rejection probability of the other test averaged over all the permutations of $\bc$. For i.i.d.\ payoffs, the two tests $\phi$ and the original one reject with the same probability. So, $\phi$ rejects with probability at most $\alpha$ for any i.i.d.\ payoffs with mean $0$, and it has at least the same power as $\psi$ for any i.i.d.\ payoffs with mean $\theta$. We have to prove that $\phi=\psi$ on every sample.

By contradiction, consider a sample with $\phi\ne\psi$, and let $z_1,\ldots,z_s$ be the distinct values of its payoffs in $(-a,b)$. From now on, we consider only samples with payoffs in $\{-a,b,z_1,\ldots,z_s\}$. For $\boldsymbol r=(r_1,\ldots,r_s)$, consider the samples where each $z_j$ appears exactly $r_j$ times, so that the other $N\triangleq n-\sum_{j=1}^sr_j$ payoffs are in $\{-a,b\}$. The functions $\psi$ and $\phi$ are symmetric. Hence, on these samples $\psi$ and $\phi$ are functions only of the number $k$ of payoffs equal to $b$, and we denote them by $\psi(k)$ and $\phi(k)$, where we omit the dependence on $\boldsymbol r$.

Fix $\boldsymbol r$. If $k<N$, we can change one payoff from $-a$ to $b$, and the number of payoffs equal to $b$ becomes $k+1$. So, by \eqref{eq:endpoint}, if $\psi(k)>0$ then $\psi(k+1)=1$, as required by Lemma~\ref{lem:np}.

Now, let $\theta'\in\{0,\theta\}$ and $\varepsilon\in(0,1)$. Consider i.i.d.\ payoffs that are equal to $z_j$ with probability $\varepsilon^{(n+1)^{j-1}}$ for $j=1,\ldots,s$, and that are in $\{-a,b\}$ otherwise. If $\varepsilon$ is small enough, the probabilities of $-a$ and $b$ can be chosen to have mean $\theta'$. The probability that each $z_j$ appears exactly $r_j$ times is proportional to
\[
 \varepsilon^{e(\boldsymbol r)}(1-p_\varepsilon)^N,
 \qquad\text{where}\quad
 e(\boldsymbol r)\triangleq\sum_{j=1}^sr_j(n+1)^{j-1},
 \quad
 p_\varepsilon\triangleq\sum_{j=1}^s\varepsilon^{(n+1)^{j-1}},
\]
and the constant $n!/(N!\,r_1!\cdots r_s!)$ does not depend on $\varepsilon$. The numbers $r_1,\ldots,r_s$ are between $0$ and $n$, so they are the digits of $e(\boldsymbol r)$ in base $n+1$. This means that different $\boldsymbol r$ have different $e(\boldsymbol r)$.

Among all the $\boldsymbol r$ for which $\phi\ne\psi$ on some sample, choose the one with the smallest $e(\boldsymbol r)$, and define $h(k)\triangleq\phi(k)-\psi(k)$ for this $\boldsymbol r$. The difference between the rejection probabilities of $\phi$ and $\psi$ is a sum over all the possible $\boldsymbol r$. The terms with a smaller exponent are zero by the choice of $\boldsymbol r$. So, if we divide this difference by $\varepsilon^{e(\boldsymbol r)}$, the terms with a larger exponent vanish as $\varepsilon\to0$, and the limit is a positive constant times $\E_{\theta'}[h(K)]$. Here, the number $K$ of payoffs equal to $b$ is binomial with parameters $N$ and $(a+\theta')/(a+b)$, because $p_\varepsilon\to0$. For $\theta'=0$, the difference is at most $0$ for every $\varepsilon$, because $\psi$ rejects with probability exactly $\alpha$ and $\phi$ with probability at most $\alpha$. For $\theta'=\theta$, it is at least $0$, by the assumption on the power. So, it holds that
\[
 \E_0[h(K)]\le0\le\E_\theta[h(K)]\,.
\]
So, by Lemma~\ref{lem:np} with $B=b$, $\phi=\psi$ on all the samples that correspond to $\boldsymbol r$, which contradicts the choice of $\boldsymbol r$.
\end{proof}

\begin{proof}[Proof of Theorem~\ref{thm:admissible}]
As shown in Section~\ref{sec:bounded}, LOOT-Bets has exact size and it satisfies \eqref{eq:endpoint}. So, by Lemma~\ref{lem:endpoint}, the rejection probability of the other test averaged over all the orders is equal to the one of LOOT-Bets on every sample. For i.i.d.\ payoffs, this immediately implies the theorem. For independent payoffs, if the other test had at least the same power as LOOT-Bets for all of them, and a larger one for some of them, the average of its power over the permutations of their laws would also be larger, while it is the power of LOOT-Bets. Finally, if a level-$\alpha$ test has at least the same power as LOOT-Bets against every alternative, this is true in particular for the ones with mean $\theta$, for each $\theta\in(0,b)$. So, the two tests have the same power against every alternative, and LOOT-Bets is admissible.
\end{proof}

\section{The randomized test of Zhu and Duchi}\label{app:maxadm}

In this section, we show that the bets \eqref{eq:empmax} are the multipliers of \citet{ZhuD26}, and we prove Proposition~\ref{prop:empmax}. Then, we construct the confidence interval of ZD-rand. Finally, we prove Theorem~\ref{thm:maxadm} and Corollary~\ref{cor:evalues}.

\noindent\textbf{Their multipliers are leave-one-out bets.}
\citet{ZhuD26} test the null hypothesis that $z_i\ge0$ and $\E[z_i\mid\bz_{-i}]\le1$ for every $i$. With $z_i=1+c_i/a$, this means $c_i\ge-a$ and $\E[c_i\mid\bc_{-i}]\le0$, without any upper bound. The sum in their condition starts at $\alpha$. So, dividing by $\alpha$ and using $z_i-1=c_i/a$ turns their multiplier $\lambda$ into a bet $\lambda/(a\alpha)$, and substituting $s=at$ turns their factor $1+s(z_j-1)$ into $1+tc_j$. Hence, their multiplier (16), denoted by $\lambda_\alpha^{\mathrm{bin}+}$, becomes the bet $x^{\max}(\bc_{-i})$ in \eqref{eq:empmax}. In the same way, if $M>0$, their statistic $D_{\bz}(\alpha)$ in (17a) is $\alpha$ times the wealth of LOOT-Bets with $b=M$.

\begin{proof}[Proof of Proposition~\ref{prop:empmax}]
(a) If $M\le0$, every $M_{-i}\le0$, so every bet is $\allin(\bc_{-i})$, and \eqref{eq:products} gives $\prod_j(1+c_j/a)$, a product of factors in $[0,1]$. If $M>0$, all the payoffs are in $[-a,M]$, so LOOT-Bets with $b=M$ has wealth in $[0,1/\alpha]$ by Theorem~\ref{thm:bounded}. Moreover, by (17b) of \citet{ZhuD26} each gain $c_i\,x^{\max}(\bc_{-i})$ is at least the one of LOOT-Bets with $b=M$. So, the same is true for the final wealth.

(b) This is a corollary of Lemma~2.1 of \citet{ZhuD26}. Indeed, by (a) it holds that $\alpha\Wealth^{\max}(\bc)\ge0$ on every sample. So, the multipliers $\lambda_\alpha^{\mathrm{bin}+}$ satisfy the condition of their lemma for the p-value that is equal to $1$ on every sample, and the lemma gives $\E[\alpha\Wealth^{\max}(\bc)]\le\alpha$. Hence, the test rejects with probability $\E[\min\{1,\alpha\Wealth^{\max}(\bc)\}]\le\alpha$.

(c) Let $c_{i^*}=M$. For $i\ne i^*$ it holds that $M_{-i}=M$, so the bet \eqref{eq:empmax} is the one of LOOT-Bets with $b=M$. If the bets on $c_{i^*}$ are equal too, the two wealths are equal, and they are at most $1/\alpha$. Otherwise, observe that the second term in \eqref{eq:empmax} for $i=i^*$ is at least the just-enough bet with $b=M$. Indeed, it is infinite if $M_{-i^*}\le0$, and otherwise its integrand is nonnegative on $[-1/M_{-i^*},0]$, which contains $[-1/M,0]$. So, the two bets on $c_{i^*}$ can be different only if the one of LOOT-Bets is $\enough(\bc_{-i^*})$, and by Lemma~\ref{lem:extreme}(b) its final wealth is $1/\alpha$. By (a), $\Wealth^{\max}(\bc)$ is at least $1/\alpha$, so both tests reject with probability 1.

(d) This is the first claim of Lemma~\ref{lem:mono} below, whose proof uses only parts (a) and (c) of this proposition.
\end{proof}

\noindent\textbf{Confidence bounds.}
With only a lower bound on the data, only lower confidence bounds are possible. For nonnegative data, test each candidate $m$ with $c_i=X_i-m$ and $a=m$, using one $U$ for all candidates, and report the infimum of the candidates not rejected at level $\alpha$. If the true mean is not rejected, this infimum is at most the true mean, so the bound is valid by Proposition~\ref{prop:empmax}(b). The rejection probability $\min\{1,\alpha\Wealth^{\max}\}$ is continuous and nonincreasing in $m$, so the bound can be computed by bisection. Indeed, let $X_{\max}\triangleq\max_iX_i$. If $X_{\max}=0$, by Proposition~\ref{prop:empmax}(a) this probability is $0$ for every $m$, and the bound is $0$. So, assume $X_{\max}>0$. For $m<X_{\max}$, by Proposition~\ref{prop:empmax}(c) this probability is the one of LOOT-Bets with $a=m$ and $b=X_{\max}-m$. Dividing the payoffs by $X_{\max}$, this is $\psi_\alpha(m/X_{\max})$ on the observations $X_i/X_{\max}\in[0,1]$, which is continuous and nonincreasing by Proposition~\ref{prop:monotone}. When $m$ is close enough to $X_{\max}$, the bet on every $c_i$ is $\allin(\bc_{-i})$, so by \eqref{eq:products} this probability tends to $\alpha\prod_iX_i/X_{\max}$ as $m$ tends to $X_{\max}$. For $m\ge X_{\max}$, by Proposition~\ref{prop:empmax}(a) it is $\alpha\prod_iX_i/m$, which decreases from the same value.

For data in $[0,1]$, we can also construct a two-sided interval. The lower endpoint is the bound above at level $\alpha=\delta/2$, and the upper endpoint is one minus the same bound calculated on $1-X_1,\ldots,1-X_n$ with $1-U$ in place of $U$. By Proposition~\ref{prop:empmax}(b), each endpoint misses $\mu$ with probability at most $\delta/2$, so the coverage is at least $1-\delta$. These tests are not exact, so unlike \eqref{eq:loop-interval}, the upper endpoint cannot come from the same test at level $1-\delta/2$. Moreover, the lower endpoint can be larger than the upper one, that is, the interval can be empty.

\noindent\textbf{Admissibility.}
To prove Theorem~\ref{thm:maxadm}, we need the just-enough bet for different upper bounds $B>0$, so we write
\[
 \enough_B(\bc_{-i})\triangleq(1/\alpha-1)\int_{-1/B}^0P_{-i}(t)\dd t\,.
\]
Denote by $\psi(\bc)\triangleq\min\{1,\alpha\Wealth^{\max}(\bc)\}$ the rejection probability of ZD-rand. We use the following facts.
\begin{itemize}\setlength{\itemsep}{0pt}
 \item[(i)] $\psi$ is symmetric, $\Wealth^{\max}(\bc)\ge0$, and the test has level $\alpha$ (Proposition~\ref{prop:empmax}).
 \item[(ii)] If $M\le0$, then $\Wealth^{\max}(\bc)=\prod_{i=1}^n(1+c_i/a)\le1$ (Proposition~\ref{prop:empmax}(a)).
 \item[(iii)] If $M>0$, then $\psi(\bc)$ is the rejection probability of LOOT-Bets with the bound $b=M$ (Proposition~\ref{prop:empmax}(c)). The bets of LOOT-Bets with this bound are $\min\{\allin(\bc_{-i}),\enough_M(\bc_{-i})\}$.
 \item[(iv)] The p-value $T_{\mathrm{bin}+}(\bc)$ in \eqref{eq:pvalue}, which we denote by $T(\bc)$ for short, is nonincreasing in each payoff \citep[Proposition~4.1]{ZhuD26}.
\end{itemize}
By definition, if $M>0$ and $c_j=M$, it holds that
\begin{equation}\label{eq:Tjust}
 T(\bc)\le\alpha
 \quad\Longleftrightarrow\quad
 \enough_M(\bc_{-j})\le\allin(\bc_{-j})\,.
\end{equation}

The first lemma says when the wealth is wasted, that is, larger than $1/\alpha$.

\begin{lemma}\label{lem:waste}
If $\Wealth^{\max}(\bc)>1/\alpha$, then $M>0$, exactly one payoff is equal to $M$, and $\psi(\bc)=1$.
\end{lemma}
\begin{proof}
By (ii), $M\le0$ implies $\Wealth^{\max}(\bc)\le1<1/\alpha$, so $M>0$. If two payoffs were equal to $M$, then $M_{-i}=M$ for every $i$. So, all the bets would be the ones of LOOT-Bets with $b=M$, and the wealth would be at most $1/\alpha$ by Theorem~\ref{thm:bounded}. The last claim is the definition of $\psi$.
\end{proof}

The second lemma says that if the test rejects with probability 1 on a sample, it does the same on any larger sample.

\begin{lemma}\label{lem:mono}
It holds that $\psi(\bc)=1$ if and only if $T(\bc)\le\alpha$. Hence, if $\psi(\bc)=1$ and $c'_i\ge c_i$ for every $i$, then $\psi(\bc')=1$.
\end{lemma}
\begin{proof}
The second claim follows from the first one, because $T(\bc')\le T(\bc)$ by (iv). To prove the first claim, observe that if $M\le0$, then $T(\bc)=1>\alpha$, and $\psi(\bc)\le\alpha<1$ by (ii). So, assume $M>0$ and let $c_j=M$.

If $T(\bc)\le\alpha$, then $\enough_M(\bc_{-j})\le\allin(\bc_{-j})$ by \eqref{eq:Tjust}. So, by (iii) and Lemma~\ref{lem:extreme}(b) with $b=M$, it holds that $\psi(\bc)=1$.

Now, assume $T(\bc)>\alpha$ and, by contradiction, $\psi(\bc)=1$. By (iii), $\psi(\bc)$ is the rejection probability of LOOT-Bets with $b=M$, which by Theorem~\ref{thm:bounded} is nondecreasing in the level and at most $1$. So, at every level $u\in[\alpha,1)$ LOOT-Bets with $b=M$ rejects with probability $1$, that is, its final wealth is $1/u$. Denote by
\[
 g_i\triangleq\int_{-1/M}^0P_{-i}(t)\dd t>0,
 \qquad
 \rho_i\triangleq\frac{g_i}{g_i+\allin(\bc_{-i})}\in(0,1)\,.
\]
At level $u$, the bet on $c_i$ is $\allin(\bc_{-i})<(1/u-1)g_i$ if $\rho_i>u$, and it is $(1/u-1)g_i$ if $\rho_i\le u$. Moreover, $c_i<c_j$ implies $\rho_i<\rho_j$. Indeed, $P_{-i}$ and $P_{-j}$ differ only in the factors $1+tc_j$ and $1+tc_i$, and all the factors are positive for $t\in(-1/M,1/a)$. So, $P_{-i}(t)<P_{-j}(t)$ for $t\in(-1/M,0)$ and $P_{-i}(t)>P_{-j}(t)$ for $t\in(0,1/a)$. Hence, $g_i<g_j$ and $\allin(\bc_{-i})>\allin(\bc_{-j})$.

This means that $T(\bc)=\rho_j$ is the largest of the $\rho_i$, and that there is $u\in[\alpha,T(\bc))$ such that the only payoffs with $\rho_i>u$ are the ones equal to $M$. If at this level the bet on every $c_i$ were $(1/u-1)g_i$, by \eqref{eq:products} with $b=M$ the final wealth would be $1/u$, because $1+tc_j=0$ for $t=-1/M$. Instead, the bets on the payoffs equal to $M>0$ are smaller, and all the others are the same. So, the final wealth is smaller than $1/u$, which is a contradiction.
\end{proof}

The third lemma is similar to the condition \eqref{eq:endpoint}.

\begin{lemma}\label{lem:maxthreshold}
Suppose that $c_l=-a$ and $\psi(\bc)>0$. Let $\bc'$ be equal to $\bc$, except that $c'_l=B$, where $B>0$ and $B\ge M$. Then, $\psi(\bc')=1$.
\end{lemma}
\begin{proof}
If $M\le0$, then $\Wealth^{\max}(\bc)=0$ by (ii), because $1+c_l/a=0$. So, $M>0$. If $\allin(\bc_{-l})\le\enough_M(\bc_{-l})$, then $\psi(\bc)=0$ by (iii) and Lemma~\ref{lem:extreme}(a) with $b=M$. So, $\enough_M(\bc_{-l})<\allin(\bc_{-l})$. Moreover, $B\ge M$ and $P_{-l}(t)\ge0$ for $t\in[-1/M,0]$, so $\enough_B(\bc_{-l})\le\enough_M(\bc_{-l})$. Hence, using $\bc'_{-l}=\bc_{-l}$, it holds that
\[
 \enough_B(\bc'_{-l})\le\enough_M(\bc_{-l})<\allin(\bc'_{-l})\,.
\]
Since $c'_l=B$ is the largest payoff of $\bc'$, \eqref{eq:Tjust} gives $T(\bc')\le\alpha$, and Lemma~\ref{lem:mono} gives $\psi(\bc')=1$.
\end{proof}

\begin{proof}[Proof of Theorem~\ref{thm:maxadm}]
Denote by $\phi(\bc)$ the rejection probability of the other test averaged over all the permutations of $\bc$. Permuting the laws of the payoffs gives independent payoffs with the same common mean, so $\phi$ satisfies the same assumptions as the original test. Also, it is enough to prove that $\phi=\psi$ on every sample: if the original test had a larger power for some payoffs, the average of its power over the permutations of their laws would be larger too, while it is the power of $\phi$.

\noindent\textbf{Smaller means.}
First, we show that $\phi$ has at least the same power as ZD-rand for any independent payoffs in $[-a,\infty)$ with common mean $\theta_1\in(0,\theta)$ too. Let $\varepsilon\in(0,1)$, and replace each payoff, independently of all the others and with probability $\varepsilon$, with the constant $\theta_1+(\theta-\theta_1)/\varepsilon$. The new payoffs are independent, they are in $[-a,\infty)$, and their mean is $(1-\varepsilon)\theta_1+\varepsilon\theta_1+\theta-\theta_1=\theta$. So, on them $\phi$ has at least the same power as ZD-rand. The probability that at least one payoff is replaced is at most $n\varepsilon$, so the power of each of the two tests changes by at most $n\varepsilon$. Hence, the claim follows for $\varepsilon\to0$.

\noindent\textbf{The choice of the sample.}
For a sample $\bc$, let $r(\bc)$ be the number of payoffs in $(-a,M)$ if $M>0$, and in $(-a,0]$ if $M\le0$. By contradiction, among the samples with $\phi\ne\psi$, consider the ones with the smallest value of $r(\bc)$, and denote this value by $r$.

\noindent\textbf{The payoffs.}
Let $\bc$ be one of these samples. Denote by $z_1,\ldots,z_r$ the payoffs counted by $r(\bc)$, and define $N\triangleq n-r$. If $M>0$, let $B\triangleq M$, so $N\ge1$. If $M\le0$, let $B$ be any number in $(0,a(1/\alpha-1))$. In both cases, $z_i\in(-a,B)$ for $i=1,\ldots,r$. For $k=0,\ldots,N$, let $\bc^{(k)}$ be the sample with the payoffs $z_1,\ldots,z_r$, $k$ payoffs equal to $B$, and $N-k$ payoffs equal to $-a$. Up to the order, $\bc=\bc^{(k)}$ for some $k\ge1$ if $M>0$, and $\bc=\bc^{(0)}$ if $M\le0$. Define $h(k)\triangleq\phi(\bc^{(k)})-\psi(\bc^{(k)})$.

Let $\theta'\in[0,B)$, and consider independent payoffs $Y_1,\ldots,Y_n$ with mean $\theta'$. For $i\le r$, $Y_i$ is equal to $z_i$ with probability $\varepsilon>0$, and it is in $\{-a,B\}$ otherwise. For $i>r$, $Y_i$ is in $\{-a,B\}$. Since $-a<\theta'<B$, the probabilities of $-a$ and $B$ can be chosen to have mean $\theta'$, if $\varepsilon$ is small enough.

We claim that $\phi=\psi$ on $(Y_1,\ldots,Y_n)$ if $Y_i\ne z_i$ for some $i\le r$. Indeed, in this case at most $r-1$ entries are different from $-a$ and $B$. If at least one entry is equal to $B$, then $B$ is the largest entry, and $r(Y_1,\ldots,Y_n)\le r-1$. If no entry is equal to $B$, at most $r-1$ entries are larger than $-a$, and again $r(Y_1,\ldots,Y_n)\le r-1$. So, the claim follows from the choice of $r$.

Hence, $\phi$ and $\psi$ can be different only if $Y_i=z_i$ for all $i\le r$. Given this event, which has probability $\varepsilon^r$, the number $K$ of payoffs equal to $B$ is binomial with parameters $N$ and $(a+\theta')/(a+B)$. So, denoting by $\E_{\theta'}$ the expectation for the mean $\theta'$, it holds that
\begin{equation}\label{eq:maxdiff}
 \E_{\theta'}[\phi(Y_1,\ldots,Y_n)]-\E_{\theta'}[\psi(Y_1,\ldots,Y_n)]=\varepsilon^r\,\E_{\theta'}[h(K)]\,.
\end{equation}

\noindent\textbf{No wasted wealth implies $h=0$.}
We now show that $h(k)=0$ for $k=0,\ldots,N$, if for $\theta'=0$ it holds that $\Wealth^{\max}(Y_1,\ldots,Y_n)\le1/\alpha$ with probability 1. In this case, $\psi(Y_1,\ldots,Y_n)=\alpha\Wealth^{\max}(Y_1,\ldots,Y_n)$, so $\E_0[\psi(Y_1,\ldots,Y_n)]=\alpha$. The level of $\phi$ and \eqref{eq:maxdiff} give $\E_0[h(K)]\le0$. Moreover, fix $\theta_1\in(0,\min\{\theta,B\})$. By the first part of the proof and \eqref{eq:maxdiff}, it holds that $\E_{\theta_1}[h(K)]\ge0$. By Lemma~\ref{lem:maxthreshold}, $\psi(\bc^{(k)})>0$ implies $\psi(\bc^{(k+1)})=1$ for $k<N$. So, Lemma~\ref{lem:np} with $\theta=\theta_1$ gives $h(k)=0$ for every $k$.

\noindent\textbf{Samples without positive payoffs.}
Suppose that $M\le0$. Then, $z_1,\ldots,z_r$ are at most $0$. Let $\theta'=0$ and suppose that $\Wealth^{\max}(\by)>1/\alpha$ for one of the possible values $\by$ of $(Y_1,\ldots,Y_n)$. By Lemma~\ref{lem:waste}, $\psi(\by)=1$ and only one entry $y_l$ is the largest one, and it is positive. So, $y_l=B$ and all the others are at most $0$. This means that $P_{-l}(t)$ is at least $1$ for $t\in[-1/B,0]$ and at most $1$ for $t\in[0,1/a]$. Hence, by \eqref{eq:pvalue} it holds that $T(\by)\ge\frac{1/B}{1/B+1/a}=\frac a{a+B}>\alpha$, and Lemma~\ref{lem:mono} gives $\psi(\by)<1$, which is a contradiction. So, no wealth is wasted, and $h(0)=0$. This means that $\phi(\bc)=\psi(\bc)$, which is a contradiction. Hence, $\phi=\psi$ on every sample with $r(\bc)=r$ and $M\le0$.

\noindent\textbf{Samples with a positive payoff.}
Suppose that $M>0$, so $B=M$ and $N\ge1$. First, we show that $h(0)=0$. The sample $\bc^{(0)}$ has only the payoffs $z_1,\ldots,z_r$ and $-a$. If one of the $z_i$ is positive, the largest one is not counted, so $r(\bc^{(0)})<r$ and $h(0)=0$ by the choice of $r$. Otherwise, $r(\bc^{(0)})=r$ and $\bc^{(0)}$ has no positive payoffs, so $h(0)=0$ by the previous case. There are two cases.
\begin{itemize}\setlength{\itemsep}{0pt}
 \item If $\psi(\bc^{(1)})=1$, then $\psi(\bc^{(k)})=1$ for every $k\ge1$ by Lemma~\ref{lem:mono}. So, $h(k)\le0$ for $k\ge1$. Fix $\theta_1\in(0,\min\{\theta,B\})$. By the first part of the proof and \eqref{eq:maxdiff}, it holds that $\E_{\theta_1}[h(K)]\ge0$. Since $h(0)=0$ and all the values of $K$ have positive probability, $h(k)=0$ for every $k$.
 \item If $\psi(\bc^{(1)})<1$, let $\theta'=0$ and suppose that $\Wealth^{\max}(\by)>1/\alpha$ for one of the possible values $\by$ of $(Y_1,\ldots,Y_n)$. By Lemma~\ref{lem:waste}, $\psi(\by)=1$, and at most one entry of $\by$ is equal to $B$, because $B$ would be the largest one. The other entries are some of $z_1,\ldots,z_r$, each of them at most once, and $-a$. So, up to the order, $\by$ is not larger than $\bc^{(1)}$ in any entry. By Lemma~\ref{lem:mono}, $\psi(\bc^{(1)})=1$, which is a contradiction. Hence, no wealth is wasted, and $h(k)=0$ for every $k$.
\end{itemize}
In both cases $\phi(\bc)=\psi(\bc)$, which contradicts the choice of $\bc$. So, $\phi=\psi$ on every sample.
\end{proof}

The first part of the proof uses arbitrarily large payoffs. The rest of it uses the power only for small means $\theta_1$, and only payoffs that are at most $\max\{M,B\}$, where $B$ can be chosen smaller than $b$ when $M\le0$. So, for payoffs in $[-a,b]$ the theorem is still true if the other test has at least the same power as ZD-rand for every mean in $(0,b)$, and ZD-rand is still admissible.

\begin{proof}[Proof of Corollary~\ref{cor:evalues}]
The variables $z_i$ have mean $1$ if and only if the payoffs $c_i=z_i-1$ have mean $0$. So, a test with level $\alpha$ for all the independent variables with means at most $1$ has also level $\alpha$ for independent payoffs in $[-1,\infty)$ with mean $0$, and its power is at least the one of ZD-rand with $a=1$ against every alternative. So, by the proof of Theorem~\ref{thm:maxadm}, the average of its rejection probability over all the orders is equal to the one of ZD-rand. Since the first one is never smaller before the average, the two probabilities are equal for every $\bz$.
\end{proof}

\section{Fast computation of LOOT-Bets}\label{app:fast}

In this section, I describe a faster implementation of Algorithm~\ref{alg:loop} and report its running time.

\noindent\textbf{Fast computation.}
Algorithm~\ref{alg:loop} evaluates the products at $\lceil n/2\rceil$ nodes in each interval. However, fewer nodes are enough. Indeed, the integrands are log-concave, since $\ln P_{-i}$ is a sum of concave functions. For large $n$ they are concentrated on a window of width of order $n^{-1/2}$ (Appendix~\ref{app:monotone}), so a fixed number of nodes suffices. The two integrals in \eqref{eq:integrals} are over different intervals, so I do the following separately on each interval. I find the maximizer of $\ln P$ by Newton's method on its decreasing derivative $\sum_jc_j/(1+tc_j)$. Then, I use Newton's method again to find the window where $\ln P$ is within about $60$ of its maximum, and I place $32$ Gauss--Legendre nodes on each side of the maximizer. In both cases, I switch to a bisection step when Newton's method leaves the interval that contains the solution. Finally, I calculate $P$ at the nodes and I obtain all the $P_{-i}$ by dividing it by $1+tc_i$. This costs $O(n)$ operations per test.

The product $P$ can overflow or underflow for large $n$, so I work with logarithms. However, one logarithm per factor is not needed: I multiply the factors in blocks of at most $32$, small enough to avoid overflow, and I sum the logarithms of the blocks. The error in the logarithm of every integral was below $10^{-13}$ for $n\le160$, compared with $300$-digit arithmetic and including samples with payoffs at both endpoints. I obtained a similar accuracy when the observations are nearly constant and the integrands may not be concentrated on a small window: in $400$ tests of this kind with $n\le30$, the largest error in the rejection probability was $4\cdot10^{-15}$. For larger $n$, I compared the rejection probabilities on binary data with \eqref{eq:binomialwealth}, and the largest difference was about $10^{-10}$ at $n=10^5$. Expanding $P_{-i}$ in powers of $t$ instead is numerically unstable for large $n$ because of cancellation.

\noindent\textbf{Timings.}
In my Python implementation, one test takes about $0.5$\,ms for $n=10^3$, $5$\,ms for $n=10^4$ and $0.05$\,s for $n=10^5$, on a single core. To calculate an endpoint of the interval (Section~\ref{sec:ci}), I use Brent's method started from the normal approximation, and I stop when the error is about $10^{-5}\widehat\sigma/\sqrt n$, where $\widehat\sigma$ is the sample standard deviation. If all the observations are equal, I use a fixed error of about $10^{-12}$. This needs about $10$ tests per endpoint, so an interval takes about $0.01$\,s, $0.1$\,s and $1$\,s for these sample sizes.

\section{Proofs for the confidence interval}\label{app:monotone}

In this section, we prove Proposition~\ref{prop:monotone} and the case $\mu\in\{0,1\}$ of Theorem~\ref{thm:coverage}, we show why randomization is needed, and we calculate the probability that the interval has zero width. Then, we prove Theorem~\ref{thm:width}, and we show that no interval, even randomized, can have a smaller asymptotic width.

\begin{proof}[Proof of Proposition~\ref{prop:monotone}]
Write $c_l=X_l-m$ and let $P_{-i}(t)$ and $P_{-ij}(t)$ be the products of the factors $1+tc_l$ over $l\ne i$ and over $l\ne i,j$. Each depends on $m$ through the $c_l$. To make the dependence on $m$ explicit, denote by $\allin(\bc_{-i};m)$ and $\enough(\bc_{-i};m)$ the values of $\allin(\bc_{-i})$ and $\enough(\bc_{-i})$ for the candidate $m$, that is, with $a=m$ and $b=1-m$.

\emph{Each bet switches once.}
Substituting $t=u/m$ and $t=-u/(1-m)$ in the two integrals in \eqref{eq:integrals} gives
\begin{align*}
 \allin(\bc_{-i};m)&=\frac1m\int_0^1\prod_{l\ne i}\left(1-u+u\frac{X_l}{m}\right)\dd u,\\
 \enough(\bc_{-i};m)&=\frac{1/\alpha-1}{1-m}\int_0^1\prod_{l\ne i}\left(1-u+u\frac{1-X_l}{1-m}\right)\dd u\,.
\end{align*}
The factors are nonnegative. As $m$ increases, those in the first integral decrease and those in the second one increase, so $\allin(\bc_{-i};m)$ strictly decreases and $\enough(\bc_{-i};m)$ strictly increases. Both are continuous, so the bet on $c_i$ is continuous and it switches at most once, from $\enough(\bc_{-i};m)$ to $\allin(\bc_{-i};m)$. Hence, $\psi_\alpha(m)$ is continuous, and between consecutive switches the set $\mathcal H\triangleq\{i:\allin(\bc_{-i};m)<\enough(\bc_{-i};m)\}$ is fixed. By \eqref{eq:order}, $X_j<X_i$ whenever $i\in\mathcal H$ and $j\notin\mathcal H$.

\emph{The gains with $i\in\mathcal H$.}
For fixed $t$, the derivatives $\partial c_i/\partial m=-1$ and $\partial P_{-i}/\partial m=-t\sum_{j\ne i}P_{-ij}(t)$ give
\[
 \frac{\partial}{\partial m}[c_iP_{-i}(t)]
 =-P_{-i}(t)-t\,c_i\sum_{j\ne i}P_{-ij}(t)
 =-\frac{\partial}{\partial t}[tP_{-i}(t)]+t\sum_{j\ne i}(X_j-X_i)P_{-ij}(t)\,.
\]
The second equality adds and subtracts $t\,\partial P_{-i}/\partial t=t\sum_{j\ne i}c_jP_{-ij}(t)$ and uses $c_j-c_i=X_j-X_i$. Now differentiate $c_i\allin(\bc_{-i};m)=c_i\int_0^{1/m}P_{-i}(t)\dd t$. The moving upper limit contributes $-c_iP_{-i}(1/m)/m^2$, and integrating the last display from $0$ to $1/m$ contributes $-P_{-i}(1/m)/m$ plus the remaining integral. The first two terms combine to
\[
 -\frac{P_{-i}(1/m)}{m}\left(1+\frac{c_i}{m}\right)=-\frac1m\prod_{l=1}^n\frac{X_l}{m},
\]
because $1+c_l/m=X_l/m$. Summing over $i\in\mathcal H$, the terms of the double sum with both $i,j\in\mathcal H$ cancel in pairs, since $P_{-ij}=P_{-ji}$. What remains is
\[
 \frac{\dd}{\dd m}\sum_{i\in\mathcal H}c_i\allin(\bc_{-i};m)
 =-\frac{|\mathcal H|}{m}\prod_{l=1}^n\frac{X_l}{m}
 +\sum_{i\in\mathcal H}\sum_{j\notin\mathcal H}(X_j-X_i)\int_0^{1/m}t\,P_{-ij}(t)\dd t\ \le\ 0,
\]
since $X_j<X_i$ in the double sum and $tP_{-ij}(t)\ge0$ on $[0,1/m]$.

\emph{The gains with $i\notin\mathcal H$.}
Reflect the data: $X'_l=1-X_l$ and $m'=1-m$, so that $c'_l=X'_l-m'=-c_l$. Substituting $t=-s$ in the integral of $\enough(\bc_{-i};m)$ shows that $c_i\enough(\bc_{-i};m)=-(1/\alpha-1)\,c'_i\allin(\bc'_{-i};m')$. In the reflected data the indices outside $\mathcal H$ carry the largest values, so the previous step shows that $\sum_{i\notin\mathcal H}c'_i\allin(\bc'_{-i};m')$ is nonincreasing in $m'$, hence nondecreasing in $m$. Multiplying by $-(1/\alpha-1)$, the sum $\sum_{i\notin\mathcal H}c_i\enough(\bc_{-i};m)$ is nonincreasing in $m$.

So between switches $\psi_\alpha(m)=\alpha(1+\sum_{i\in\mathcal H}c_i\allin(\bc_{-i};m)+\sum_{i\notin\mathcal H}c_i\enough(\bc_{-i};m))$ is nonincreasing, and since it is continuous with finitely many switches, it is nonincreasing on $(0,1)$.
\end{proof}

\noindent\textbf{The wealth on binary data.}
Consider the bets $x^*(k)$ of Theorem~\ref{thm:binary}, and let $s$ be the index in its proof. It holds that $\Wealth(k)=0$ for $k<s$ and $\Wealth(k)=1/\alpha$ for $k>s$. The size of the test is $\alpha=\Pr_{H_0}\{K>s\}+\alpha\Wealth(s)\Pr_{H_0}\{K=s\}$, which gives $\Wealth(s)$. Hence, it holds that
\begin{equation}\label{eq:binomialwealth}
 \alpha\Wealth(k)=\min\left\{1,\max\left\{0,\frac{\alpha-\Pr_{H_0}\{K>k\}}{\Pr_{H_0}\{K=k\}}\right\}\right\},
\end{equation}
because the fraction is at most $0$ for $k<s$, and at least $1$ for $k>s$. In particular, $\Wealth(k)=1/\alpha$ if and only if $\Pr_{H_0}\{K\ge k\}\le\alpha$, that is, when the binomial test without randomization rejects.

\begin{proof}[Proof of Theorem~\ref{thm:coverage} for $\mu\in\{0,1\}$]
If $\mu=0$, all observations are zero. For every candidate all payoffs equal $-m=-a$, so by \eqref{eq:binomialwealth} with $p_0=m$,
\[
 \psi_\alpha(m)=\max\left\{0,\frac{\alpha-1+(1-m)^n}{(1-m)^n}\right\},
\]
which is nonincreasing in $m$ and tends to $\alpha$ as $m\downarrow0$. Hence the lower endpoint is positive exactly when $U<\delta/2$, while the upper endpoint cannot be below $0$. So the coverage is $1-\delta/2$. If $\mu=1$, all payoffs equal $1-m=b$, and $\psi_{1-\delta/2}(m)=\min\{1,(1-\delta/2)/m^n\}$ decreases to $1-\delta/2$ as $m\uparrow1$. So the upper endpoint is below $1$ exactly when $U>1-\delta/2$, while the lower endpoint cannot exceed $1$.
\end{proof}

\noindent\textbf{Why randomize?}
On binary data the test could also reject only when wealth reaches $1/\alpha$, which gives the usual binomial test by \eqref{eq:binomialwealth}. With bounded data this fails: if every $X_i<1$, then $\psi_\alpha(m)<1$ for every candidate $m\in(0,1)$ and every $\alpha<1$, so no candidate is ever rejected. Indeed, $\enough(\bc_{-i})$ tends to $0$ as $\alpha\uparrow1$, so for $\alpha$ close enough to $1$ the bet on every $c_i$ is $\enough(\bc_{-i})$, and by \eqref{eq:products} $\psi_\alpha(m)=1-(1-\alpha)\prod_i\frac{1-X_i}{1-m}<1$. Since $\psi_\alpha(m)$ is nondecreasing in $\alpha$, it stays below one at all smaller levels too. Randomization allows the test to reject even when no observation reaches the upper bound.

\noindent\textbf{Intervals of zero width.}
The interval can also be a single point, $0$ or $1$, even if $0<\mu<1$. Indeed, when $m$ is small enough the bet on every $c_i$ is $\enough(\bc_{-i})$, so by \eqref{eq:products} $\psi_{1-\delta/2}(m)$ tends to $1-(\delta/2)\prod_{i=1}^n(1-X_i)$ as $m\downarrow0$. If $U$ is at least this value, both endpoints are $0$. The observations are independent, so this happens with probability $(\delta/2)(1-\mu)^n$. In the same way, both endpoints are $1$ with probability $(\delta/2)\mu^n$. For example, for $n=10$, $\mu=0.1$ and $\delta=0.05$ the interval is a single point with probability $0.87\%$. This does not contradict Theorem~\ref{thm:coverage}, because these intervals are among the ones that do not contain $\mu$.

\noindent\textbf{Asymptotic width.}
We now prove Theorem~\ref{thm:width}. We first show that all the bets switch together, adapting the expansion of \citet[Section~6.2]{ZhuD26}.

\begin{proposition}\label{prop:gauss}
Let $X_i\in[0,1]$ be i.i.d.\ with mean $\mu\in(0,1)$ and variance $\sigma^2>0$. Fix $z\in\mathbb R$ and consider the candidate $m_n\triangleq\bar X_n-z\sigma/\sqrt n$, which is in $(0,1)$ almost surely for all $n$ large enough. Set $c_i=X_i-m_n$, $a=m_n$, and $b=1-m_n$. Then, almost surely,
\begin{equation}\label{eq:share}
 \max_{i}|\rho_i-\Phi(-z)|\to0,
 \qquad
 \rho_i\triangleq\frac{\int_{-1/b}^0P_{-i}(t)\dd t}{\int_{-1/b}^{1/a}P_{-i}(t)\dd t}\,.
\end{equation}
Moreover, there is a constant $\gamma>0$ such that, almost surely, $\max\{P(1/a),P(-1/b)\}\le e^{-\gamma n}$ for all $n$ large enough.
\end{proposition}
The bet on $c_i$ is $\enough(\bc_{-i})<\allin(\bc_{-i})$ exactly when $\rho_i<\alpha$. Indeed, by \eqref{eq:integrals} this inequality means $(1-\alpha)\int_{-1/b}^0P_{-i}(t)\dd t<\alpha\int_0^{1/a}P_{-i}(t)\dd t$, that is, $\rho_i<\alpha$. So, for large $n$ the bet on every $c_i$ is $\enough(\bc_{-i})$ if $\Phi(-z)<\alpha$, and it is $\allin(\bc_{-i})$ if $\Phi(-z)>\alpha$. By \eqref{eq:products}, in the first case $\psi_\alpha(m_n)=1-(1-\alpha)P(-1/b)$, and in the second one $\psi_\alpha(m_n)=\alpha P(1/a)$. By the last claim, these tend to $1$ and $0$.
\begin{proof}
By the definition of $m_n$, it holds that $\sum_jc_j=z\sigma\sqrt n$ and $s_n\triangleq n^{-1}\sum_jc_j^2=n^{-1}\sum_j(X_j-\bar X_n)^2+z^2\sigma^2/n$. So, by the strong law of large numbers, almost surely $m_n\to\mu$ and $s_n\to\sigma^2$. In the rest of the proof, we consider a sequence of observations for which these two limits hold.

To prove \eqref{eq:share}, it is enough to show that $\rho_{i_n}\to\Phi(-z)$ for any sequence of indices $i_n$, because $i_n$ can be the index that attains the maximum. Substitute $t=y/(\sigma\sqrt n)$ in the integrals in $\rho_{i_n}$, so that $P_{-i_n}(t)=f_n(y)\triangleq\prod_{j\ne i_n}(1+yc_j/(\sigma\sqrt n))$, and the limits of integration are $-\sigma\sqrt n/b$ and $\sigma\sqrt n/a$. We set $f_n(y)=0$ if $y$ is outside these limits.

\emph{Pointwise limit.}
Fix $y$. For large $n$, $y$ is inside the limits of integration and $|yc_j/(\sigma\sqrt n)|\le1/2$ for every $j$. For $|x|\le1/2$ it holds that $|\ln(1+x)-x+x^2/2|\le|x|^3$, so
\[
 \left|\ln f_n(y)-\frac{y}{\sigma\sqrt n}\sum_{j\ne i_n}c_j+\frac{y^2}{2\sigma^2n}\sum_{j\ne i_n}c_j^2\right|\le\frac{|y|^3}{\sigma^3\sqrt n}\,.
\]
Since $|c_{i_n}|\le1$, removing one observation does not change the limits of the two sums. Hence, the first term with the sum tends to $yz$ and the second one to $y^2/2$, that is, $f_n(y)\to e^{yz-y^2/2}$.

\emph{Integrable bound.}
Fix a closed interval $\mathcal K\subset(0,1)$ that contains $\mu$ in its interior, and let $n$ be large enough to have $m_n\in\mathcal K$ and $|s_n-\sigma^2|\le\sigma^2/4$. Hence, $1/a$ and $1/b$ are at most $\kappa\triangleq\max_{m\in\mathcal K}\max\{1/m,1/(1-m)\}$. For $t\in[-1/b,1/a]$, each $x=tc_j$ lies in $[-1,\kappa]$, because $1+tc_j\ge0$ and $|c_j|\le1$. The function $(x-\ln(1+x))/x^2$ is positive and continuous on $[-1,\kappa]$, with value $1/2$ at $0$ and $+\infty$ at $-1$, so it is at least some $C>0$ there. That is, $\ln(1+x)\le x-Cx^2$. Summing over $j\ne i_n$ gives, for large $n$,
\[
 \ln f_n(y)\le y\left(z-\frac{c_{i_n}}{\sigma\sqrt n}\right)-\frac{Cy^2}{\sigma^2n}\sum_{j\ne i_n}c_j^2\le(|z|+1)|y|-\frac{Cy^2}{2},
\]
since $n^{-1}\sum_{j\ne i_n}c_j^2\ge\sigma^2/2$. So, $f_n(y)\le\exp((|z|+1)|y|-Cy^2/2)$, which is integrable and does not depend on $n$.

\emph{Integrating.}
By the dominated convergence theorem and completing the square, it holds that
\[
 \int_{-\infty}^0f_n(y)\dd y\to\int_{-\infty}^0e^{yz-y^2/2}\dd y=\sqrt{2\pi}\,e^{z^2/2}\,\Phi(-z),\qquad\int_{-\infty}^{\infty}f_n(y)\dd y\to\sqrt{2\pi}\,e^{z^2/2}\,.
\]
The ratio of the two integrals of $f_n$ is $\rho_{i_n}$, so $\rho_{i_n}\to\Phi(-z)$. This proves \eqref{eq:share}.

\emph{The products.}
Summing $\ln(1+x)\le x-Cx^2$ over all $j$ at $t=1/a$ and at $t=-1/b$, and using $a,b\le1$ and $s_n\ge3\sigma^2/4$, it holds that
\[
 \max\{\ln P(1/a),\ln P(-1/b)\}\le\kappa\sigma|z|\sqrt n-\frac{3C\sigma^2n}{4}\,.
\]
So, the claim holds with $\gamma=C\sigma^2/2$.
\end{proof}

\begin{proof}[Proof of Theorem~\ref{thm:width}]
Let $z_\alpha\triangleq\Phi^{-1}(1-\alpha)=-\Phi^{-1}(\alpha)$, and denote by $m_n(z)$ the candidate in Proposition~\ref{prop:gauss}. If $z>z_\alpha$, then $\Phi(-z)<\alpha$, so almost surely for $n$ large enough the bet on every $c_i$ is $\enough(\bc_{-i})$ and $1-\psi_\alpha(m_n(z))=(1-\alpha)P(-1/b)\le e^{-\gamma n}$. In the same way, if $z<z_\alpha$, almost surely for $n$ large enough the bet on every $c_i$ is $\allin(\bc_{-i})$ and $\psi_\alpha(m_n(z))=\alpha P(1/a)\le e^{-\gamma n}$.

Fix $\varepsilon>0$, and denote by $U_n$ the uniform draw used with $n$ observations. The draws are independent of the data, and they can be all equal or different. Given the data, the probability that
\begin{equation}\label{eq:bracket}
 \psi_\alpha(m_n(z_\alpha+\varepsilon))>U_n\ge\psi_\alpha(m_n(z_\alpha-\varepsilon))
\end{equation}
does not hold is at most $1-\psi_\alpha(m_n(z_\alpha+\varepsilon))+\psi_\alpha(m_n(z_\alpha-\varepsilon))$. Almost surely, this is at most $2e^{-\gamma n}$ for $n$ large enough, where $\gamma$ is the smaller of the two constants for $z_\alpha+\varepsilon$ and $z_\alpha-\varepsilon$. The sum over $n$ is finite, so by the Borel--Cantelli lemma, almost surely \eqref{eq:bracket} holds for all $n$ large enough.

When \eqref{eq:bracket} holds, Proposition~\ref{prop:monotone} gives $\psi_\alpha(m)>U_n$ for every $m\le m_n(z_\alpha+\varepsilon)$, so $Q_\alpha\ge m_n(z_\alpha+\varepsilon)$, while $Q_\alpha\le m_n(z_\alpha-\varepsilon)$ by definition. Thus, almost surely, $|\sqrt n(Q_\alpha-\bar X_n)/\sigma+z_\alpha|\le\varepsilon$ for all $n$ large enough. Taking a sequence of $\varepsilon$ that goes to zero gives the expansion of $Q_\alpha$. Subtracting the expansions at $\alpha=\delta/2$ and $\alpha=1-\delta/2$ and using $\Phi^{-1}(1-\delta/2)=-\Phi^{-1}(\delta/2)$ gives the width.
\end{proof}

\noindent\textbf{The random draw rarely matters.}
Up to an event of probability zero, LOOT-Bets rejects the true mean if and only if $Q_\alpha>\mu$, as shown in the proof of Theorem~\ref{thm:coverage}. By \eqref{eq:width}, this is equivalent to $\sqrt n(\bar X_n-\mu)/\sigma>\Phi^{-1}(1-\alpha)+o(1)$, which without the $o(1)$ term is the rule of the one-sided $z$-test that knows $\sigma$. By the central limit theorem, the probability that the $o(1)$ term changes the decision goes to zero, so the two tests take the same decision with probability tending to 1.

\noindent\textbf{The best possible width.}
As said in Section~\ref{sec:ci}, no interval with coverage at least $1-\delta$ at every sample size, for every law on $[0,1]$, can have an asymptotic width smaller than the one in \eqref{eq:width}. \citet[Theorem~2.1(i)]{romanoWolf2000} proved it for intervals that depend only on the data. However, their proof is also valid with randomization: it is enough to add $U$ to the observations. Indeed, $U$ is independent of the data and its law is always the same, so the likelihood ratios do not change, and they are the only property of the observations used in their asymptotic minimax argument.

\section{Confidence level tending to 1}\label{app:regimes}

In this section, we let the level depend on $n$, and we show that the interval of Section~\ref{sec:ci} is still asymptotically optimal when the confidence level tends to 1. The two regimes and the notion of optimality are the ones that \citet{ming2026} used for the interval of \citet{gaffke2005}. For a law $F$ on $[0,1]$ and $0<m<1$, define
\[
 d(F,m)\triangleq\min\left\{\mathrm{KL}(F\,\|\,F')\colon F'\text{ is a law on }[0,1]\text{ with mean }m\right\}\,.
\]
If $F$ has mean $\mu\in(0,1)$, for any $c>0$ the equation $d(F,m)=c$ has exactly one solution $\ell_c<\mu$ and one solution $u_c>\mu$~\citep[Appendix~A.15]{ming2026}.

\begin{theorem}\label{thm:regimes}
Let $X_i\in[0,1]$ be i.i.d.\ from a law $F$ with mean $\mu\in(0,1)$ and variance $\sigma^2$. Let $\alpha_n\in(0,1/2)$ and $h_n\triangleq\ln(1/\alpha_n)$.
\begin{enumerate}\setlength{\itemsep}{0pt}
 \item[(a)] If $\sigma^2>0$, $h_n\to\infty$, and $h_n/n\to0$, then, with $r_n\triangleq\sigma\sqrt{2h_n/n}$, it holds that
 \[
  \frac{\mu-Q_{\alpha_n}}{r_n}\xrightarrow{P}1,\qquad\frac{Q_{1-\alpha_n}-\mu}{r_n}\xrightarrow{P}1\,.
 \]
 \item[(b)] If $h_n/n\to c\in(0,\infty)$, then $Q_{\alpha_n}\xrightarrow{P}\ell_c$ and $Q_{1-\alpha_n}\xrightarrow{P}u_c$.
 \item[(c)] These limits are the best possible ones. Let $[\ell_n,u_n]$ be intervals, possibly randomized, with coverage at least $1-2\alpha_n$ for every law on $[0,1]$. Then, for every $\varepsilon\in(0,1)$, the probabilities of $\ell_n>\mu-(1-\varepsilon)r_n$ and $u_n<\mu+(1-\varepsilon)r_n$ tend to zero in the regime of part (a), and the ones of $\ell_n>\ell_c+\varepsilon$ and $u_n<u_c-\varepsilon$ tend to zero in the regime of part (b).
\end{enumerate}
\end{theorem}
Part (c) is due to \citet[Theorems~5.3 and~5.4]{ming2026}, where the limits $\ell_c$ and $u_c$ come from the bounds of \citet{deep2026}. They consider intervals that depend only on the data, and below we show a short proof, with the same change of measure, that is also valid with randomization. Parts (a) and (b) follow from a finite-sample property of LOOT-Bets: if some constant bet in $[0,1/m]$ would have obtained a wealth larger than $1/(\alpha m)$ on the payoffs $X_i-m$, then LOOT-Bets rejects the candidate $m$ with probability close to 1 (Proposition~\ref{prop:hindsight}).

To prove the theorem, we first compare LOOT-Bets with the best constant bet in hindsight. As in Section~\ref{sec:ci}, we set $c_i=X_i-m$, $a=m$, and $b=1-m$. So, $P(t)=\prod_{i=1}^n(1+t(X_i-m))$ is the final wealth of the sequential rule that always bets the fraction of money corresponding to $t$.

\begin{proposition}\label{prop:hindsight}
Fix data in $[0,1]^n$, $m\in(0,1)$, and $\alpha\in(0,1)$, and define $G\triangleq\max_{0\le t\le1/m}P(t)$. If $G>1/(\alpha m)$, then
\[
 1-\psi_\alpha(m)\le G^{-m/(1-m)}\,.
\]
\end{proposition}
\begin{proof}
Fix $i$ and let $G_i\triangleq\max_{0\le t\le1/m}P_{-i}(t)$. For $0\le t\le1/m$ it holds that $1+tc_i\le1+(1-m)/m=1/m$, so $P(t)=(1+tc_i)P_{-i}(t)\le P_{-i}(t)/m$. Hence, $G_i\ge mG>1/\alpha>1$. Since $P_{-i}(0)=1$, this maximum is attained at some $t^*\in(0,1/m]$.

The function $\ln P_{-i}$ is concave on $[-1/b,1/a]$, because it is a sum of logarithms of nonnegative affine functions, and it is equal to $0$ at $t=0$ and to $\ln G_i$ at $t=t^*$. So, $P_{-i}(t)\ge G_i^{t/t^*}$ for $0\le t\le t^*$, and $P_{-i}(t)\le G_i^{t/t^*}$ for $t\le0$. Integrating these two bounds, as in the proof of Theorem~5.2 of \citet{ZhuD26}, it holds that
\[
 \int_0^{1/a}P_{-i}(t)\dd t\ge\int_0^{t^*}G_i^{t/t^*}\dd t=\frac{t^*(G_i-1)}{\ln G_i},
 \qquad
 \int_{-1/b}^0P_{-i}(t)\dd t\le\int_{-\infty}^0G_i^{t/t^*}\dd t=\frac{t^*}{\ln G_i}\,.
\]
Hence, the quantity $\rho_i$ in \eqref{eq:share} satisfies $\rho_i\le1/G_i<\alpha$. This is true for every $i$, so the bet on every $c_i$ is $\enough(\bc_{-i})$ and by \eqref{eq:products} it holds that $1-\psi_\alpha(m)=(1-\alpha)P(-1/b)$.

In the same way, $\ln P$ is concave, and $G$ is attained at some $t^\circ\in(0,1/a]$. So, $P(-1/b)\le G^{-1/(bt^\circ)}\le G^{-a/b}$, where the last inequality uses $G>1$ and $t^\circ\le1/a$.
\end{proof}

\begin{proof}[Proof of Theorem~\ref{thm:regimes}]
It is enough to consider the lower endpoints. Indeed, consider the observations $1-X_i$ and the candidate $1-m$, so that the payoffs change sign and $a$ and $b$ exchange their roles. By \eqref{eq:integrals}, at level $\alpha$ the bets on the new payoffs are $\alpha^{-1}-1$ times the bets on the old ones at level $1-\alpha$, with $\allin$ and $\enough$ exchanged. Hence, LOOT-Bets at level $\alpha$ rejects this candidate with probability $1-\psi_{1-\alpha}(m)$. Moreover, $1-U$ is uniform on $(0,1)$. Hence, $1-Q_{1-\alpha}$ has the same distribution as the lower endpoint $Q_\alpha$ calculated on $1-X_1,\ldots,1-X_n$. In part (c), it is enough to consider the interval $[1-u_n,1-\ell_n]$.

\noindent\textbf{The endpoint is not too small.}
Let $m_n\in(0,1)$ be deterministic candidates that converge to a point in $(0,1)$, and let $G$ be the maximum in Proposition~\ref{prop:hindsight} with $m=m_n$. Suppose that
\begin{equation}\label{eq:hindsight}
 \Pr\{\ln G\ge(1+\zeta)h_n\}\to1\quad\text{for some }\zeta>0\,.
\end{equation}
Since $h_n\to\infty$ and $\ln(1/m_n)$ is bounded, with probability tending to one it holds that $G>1/(\alpha_nm_n)$. So, Proposition~\ref{prop:hindsight} gives $\psi_{\alpha_n}(m_n)\to1$ in probability, and $U<\psi_{\alpha_n}(m_n)$ with probability tending to one. In this case, Proposition~\ref{prop:monotone} implies $Q_{\alpha_n}\ge m_n$. It remains to prove \eqref{eq:hindsight} for the right candidates.

In the regime of part (a), fix $\varepsilon>0$ and take $m_n=\mu-(1+\varepsilon)r_n$ and $t_n=(1+\varepsilon)r_n/\sigma^2$, which is smaller than $1/m_n$ for large $n$. Since $r_n\to0$ and $r_n\sqrt n\to\infty$, by the central limit theorem and the law of large numbers it holds that
\[
 \frac1n\sum_{i=1}^n(X_i-m_n)=(1+\varepsilon)r_n(1+o_P(1)),\qquad\frac1n\sum_{i=1}^n(X_i-m_n)^2=\sigma^2+o_P(1)\,.
\]
Using $\ln(1+x)\ge x-x^2/2-|x|^3$ for $|x|\le1/2$, we obtain
\[
 \ln G\ge\ln P(t_n)\ge\frac{(1+\varepsilon)^2nr_n^2}{2\sigma^2}(1+o_P(1))=(1+\varepsilon)^2h_n(1+o_P(1)),
\]
which implies \eqref{eq:hindsight}. Hence, $Q_{\alpha_n}\ge\mu-(1+\varepsilon)r_n$ with probability tending to one.

In the regime of part (b), fix $m\in(0,\ell_c)$ and take $m_n=m$. Since $d(F,\cdot)$ is strictly decreasing on $(0,\mu)$, it holds that $d(F,m)>c$. Moreover, \citet[Appendix~A.15]{ming2026} proved that $\frac1n\ln G$ converges to $d(F,m)$ almost surely. Since $h_n/n\to c$, this implies \eqref{eq:hindsight} for any $\zeta>0$ with $(1+\zeta)c<d(F,m)$. Hence, $Q_{\alpha_n}\ge m$ with probability tending to one, for every $m<\ell_c$.

\noindent\textbf{No endpoint can be larger.}
We now prove part (c). Let $F'$ be a law on $[0,1]$ with mean $v$ such that $F$ has a density with respect to $F'$, and let $L$ be the product of the values of this density on $X_1,\ldots,X_n$. We use $\Pr_F$ and $\Pr_{F'}$ to denote the law of the observations. The coverage of $[\ell_n,u_n]$ implies that $\Pr_{F'}\{\ell_n>v\}\le2\alpha_n$. Hence, for any $\zeta\in(0,1)$ it holds that
\begin{equation}\label{eq:measure}
 \Pr_F\{\ell_n>v\}
 \le\Pr_F\{L>\alpha_n^{-(1-\zeta)}\}+\alpha_n^{-(1-\zeta)}\Pr_{F'}\{\ell_n>v\}
 \le\Pr_F\{\ln L>(1-\zeta)h_n\}+2\alpha_n^\zeta,
\end{equation}
where in the first inequality we change the measure from $F$ to $F'$ on the event $L\le\alpha_n^{-(1-\zeta)}$. This is also true if $\ell_n$ uses a random draw independent of the observations, because its law does not depend on $F$. The last term tends to zero, so it is enough to choose $F'$ and $\zeta$ such that $\ln L\le(1-\zeta)h_n$ with probability tending to one.

In the regime of part (a), let $v=\mu-(1-\varepsilon)r_n$ and $t=(1-\varepsilon)r_n/\sigma^2$, and let $F'$ be the law with density $1-t(x-\mu)$ with respect to $F$. This density is positive for $n$ large enough, because $r_n\to0$. Moreover, $F'$ has total mass $1$ and mean $\mu-t\sigma^2=v$. Using $-\ln(1-x)=x+x^2/2+O(|x|^3)$, it holds that
\[
 \ln L=-\sum_{i=1}^n\ln(1-t(X_i-\mu))=t\sum_{i=1}^n(X_i-\mu)+\frac{t^2}2\sum_{i=1}^n(X_i-\mu)^2+O(nt^3)\,.
\]
The first term is $O_P(t\sqrt n)=O_P(\sqrt{h_n})$, and by the law of large numbers the second one is $\frac{nt^2\sigma^2}2(1+o_P(1))=(1-\varepsilon)^2h_n(1+o_P(1))$. So, $\ln L=(1-\varepsilon)^2h_n(1+o_P(1))$, and we can take $\zeta=\varepsilon$, because $(1-\varepsilon)^2<1-\varepsilon$.

In the regime of part (b), it is enough to consider $\varepsilon$ small enough to have $v\triangleq\ell_c+\varepsilon<\mu$. Let $F'$ be a law that attains the minimum in $d(F,v)$. Since $d(F,\cdot)$ is strictly decreasing on $(0,\mu)$, it holds that $d(F,v)<c$. By the law of large numbers, $\frac1n\ln L$ converges to $d(F,v)$ in probability. Since $h_n/n\to c$, we can take any $\zeta\in(0,1)$ with $d(F,v)<(1-\zeta)c$. This proves part (c).

\noindent\textbf{Conclusion.}
By Theorem~\ref{thm:coverage} with $\delta=2\alpha_n$, the interval $[Q_{\alpha_n},Q_{1-\alpha_n}]$ has coverage at least $1-2\alpha_n$ for every law on $[0,1]$. So, part (c) also applies to it, and together with the lower bounds on $Q_{\alpha_n}$ it gives parts (a) and (b).
\end{proof}

\section{Additional experimental results}\label{app:cdf}

\begin{figure}[p]
\centering
\includegraphics[width=\textwidth]{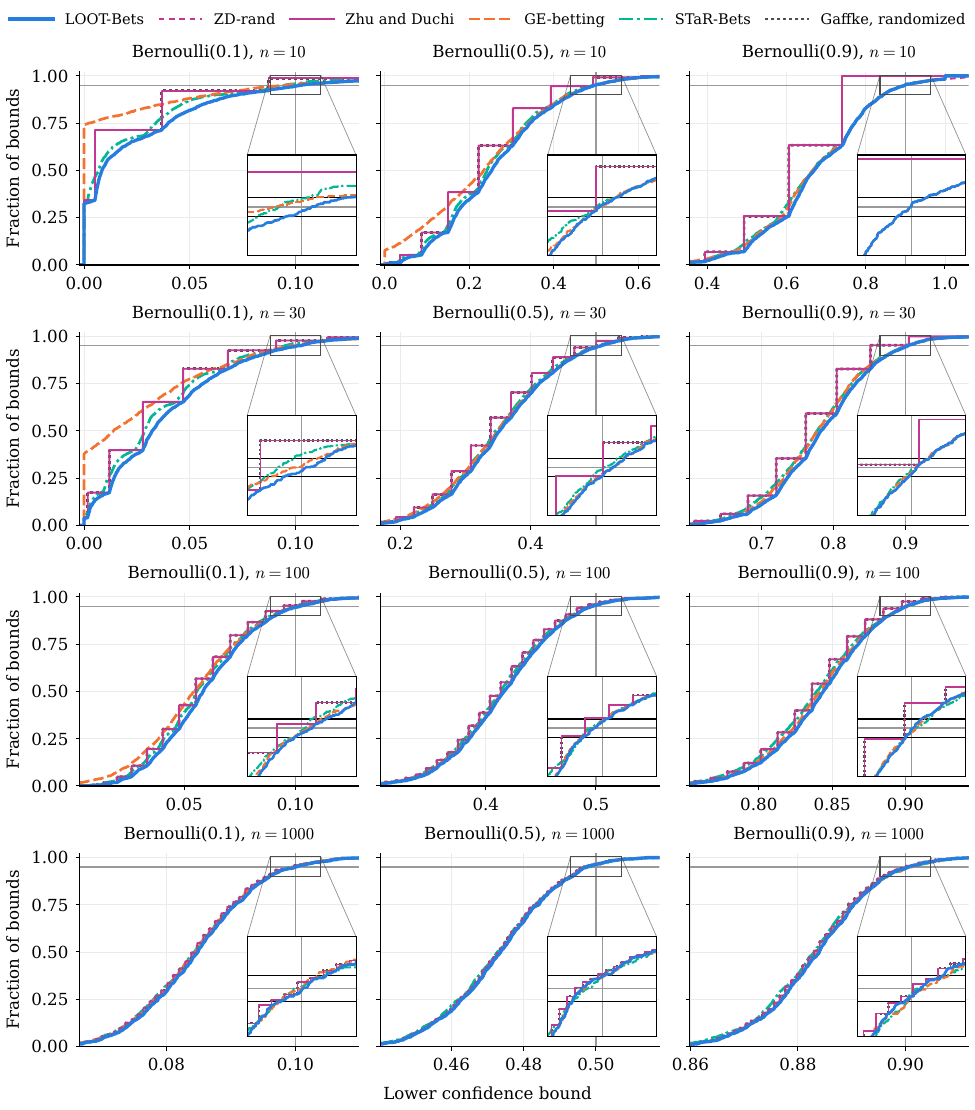}
\caption{Empirical CDFs of the $95\%$ lower confidence bounds for the Bernoulli laws. The lines and the zoomed boxes have the same meaning as in Figure~\ref{fig:cdf}.}
\label{fig:cdfbern}
\end{figure}

\begin{figure}[p]
\centering
\includegraphics[width=\textwidth]{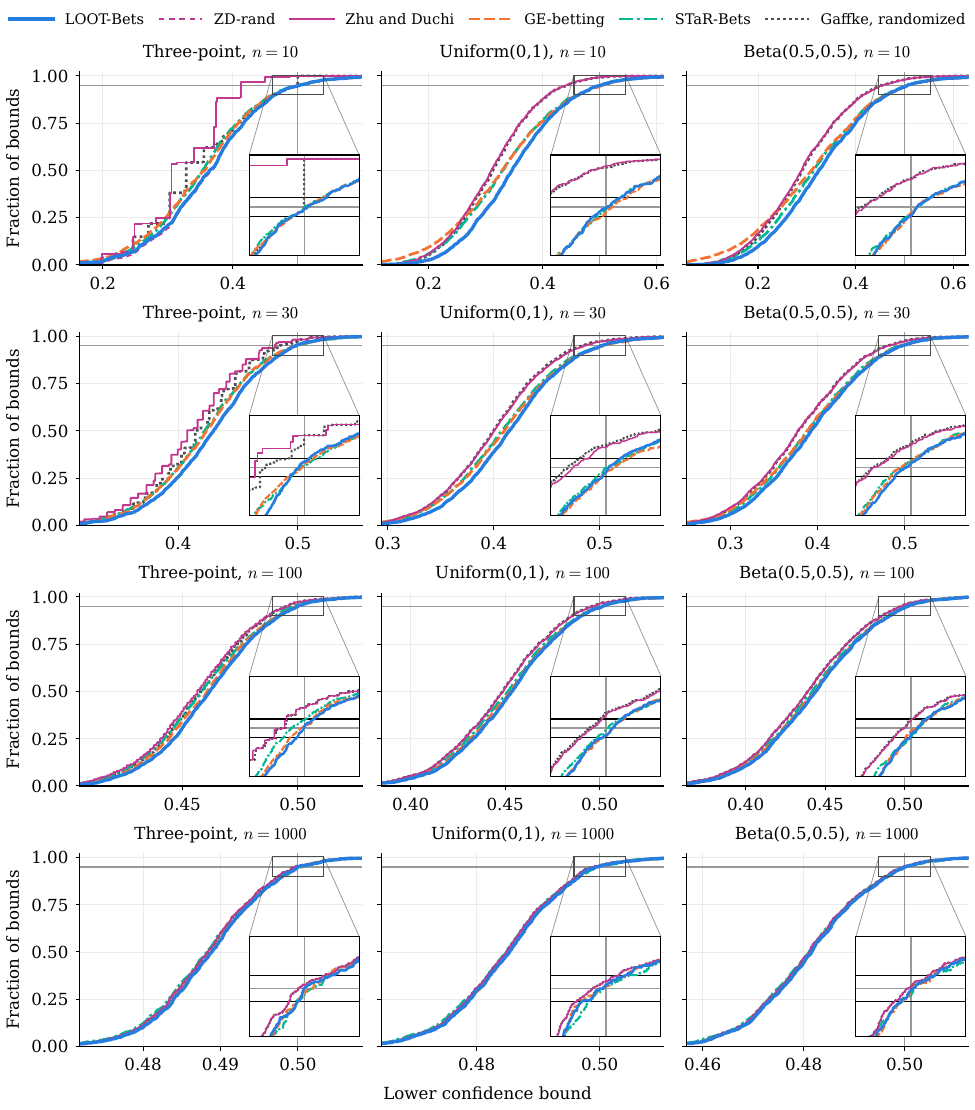}
\caption{Empirical CDFs of the $95\%$ lower confidence bounds for the three-point, uniform and Beta$(0.5,0.5)$ laws. The lines and the zoomed boxes have the same meaning as in Figure~\ref{fig:cdf}.}
\label{fig:cdfsym}
\end{figure}

\begin{figure}[p]
\centering
\includegraphics[width=\textwidth]{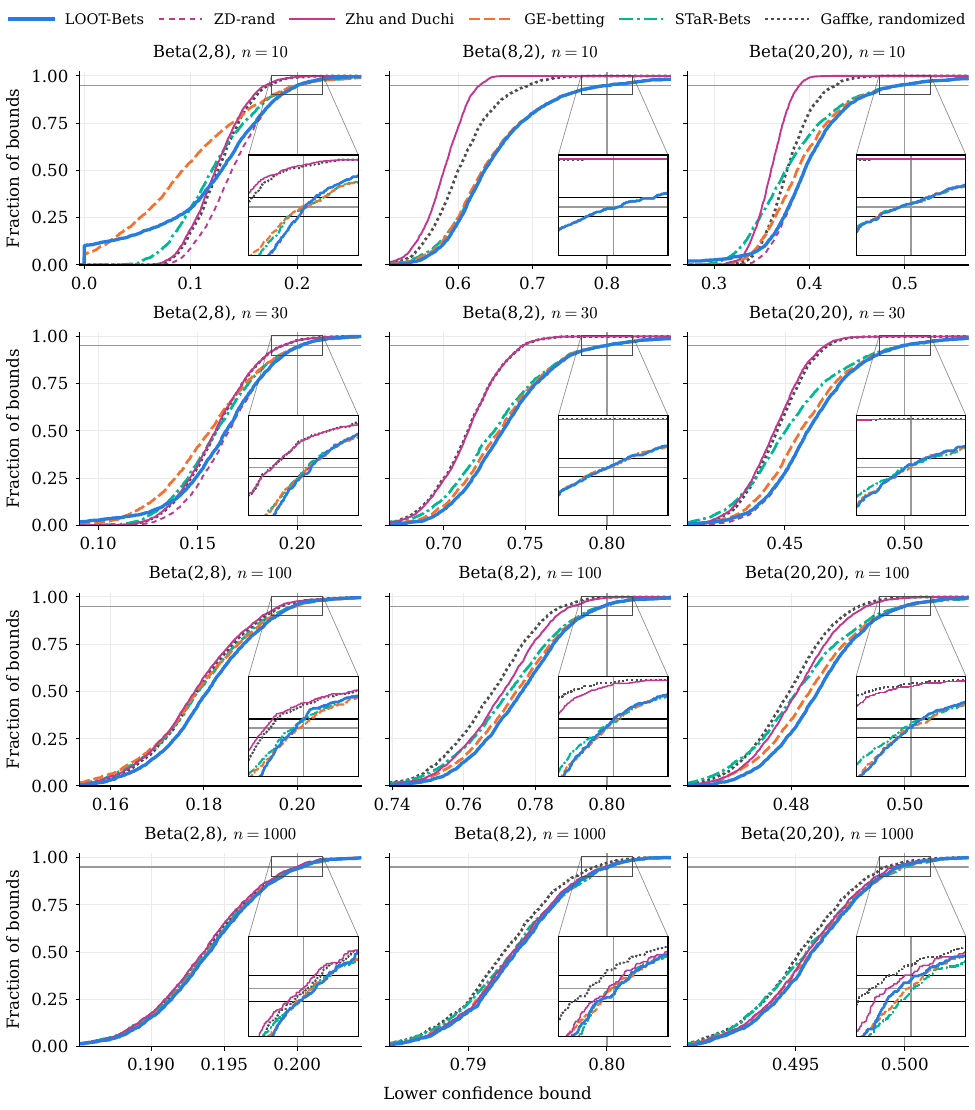}
\caption{Empirical CDFs of the $95\%$ lower confidence bounds for the laws Beta$(2,8)$, Beta$(8,2)$ and Beta$(20,20)$. The lines and the zoomed boxes have the same meaning as in Figure~\ref{fig:cdf}.}
\label{fig:cdfbeta}
\end{figure}

In this section I show the empirical CDFs of the lower confidence bounds in all the settings of the comparison in Section~\ref{sec:numerics}. Figure~\ref{fig:cdfbern} contains the Bernoulli laws, Figure~\ref{fig:cdfsym} the three-point, uniform and Beta$(0.5,0.5)$ laws, and Figure~\ref{fig:cdfbeta} the other Beta laws. I used $2000$ samples for $n\in\{10,30,100\}$ and $1000$ samples for $n=1000$.

\begin{figure}[t]
\centering
\includegraphics[width=\textwidth]{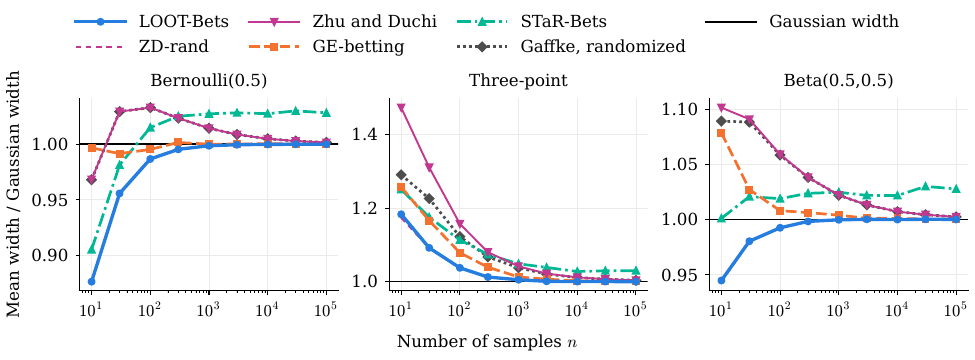}
\caption{Mean width of the two-sided $95\%$ intervals, divided by the Gaussian width, for the other laws. The setup is the same as in Figure~\ref{fig:width}.}
\label{fig:widthother}
\end{figure}

Figure~\ref{fig:widthother} shows the mean width of the two-sided intervals for the laws that are not in Figure~\ref{fig:width}. I do not show Bernoulli$(0.9)$ and Beta$(8,2)$, because their widths have the same distribution as the ones of Bernoulli$(0.1)$ and Beta$(2,8)$. Table~\ref{tab:lower} compares the lower bounds of ZD-rand and of the test of \citet{ZhuD26} with the ones of LOOT-Bets, on the same samples. To check the coverage of LOOT-Bets without the noise of $U$, I also averaged the coverage given the data, $\psi_{1-\delta/2}(\mu)-\psi_{\delta/2}(\mu)$, over $2000$ to $4000$ samples. This gave $0.955\pm0.009$, $0.952\pm0.009$ and $0.9497\pm0.0008$ (two standard errors) for the three-point and uniform laws at $n=1000$ and for Beta$(20,20)$ at $n=30$.

\noindent\textbf{Details on the intervals.}
If the lower endpoint is larger than the upper one, I consider the interval empty and its width equal to zero. This never happens for LOOT-Bets and it happens in at most $2.1\%$ of the samples in each setting for the other methods. The difference between the mean widths of GE-betting and of LOOT-Bets is larger than two paired standard errors in all the settings with $n\le1000$, but only in $13$ out of $28$ with $n\ge3000$. For $n\ge3000$, the empirical coverage of LOOT-Bets is between $0.925$ and $0.975$, where two standard errors are $0.03$ because I used only $200$ repetitions.

\noindent\textbf{The tests of Zhu and Duchi.}
Table~\ref{tab:width} compares the widths of the intervals of ZD-rand and of the original test of \citet{ZhuD26} with the ones of LOOT-Bets. The two methods ZD-rand and LOOT-Bets differ only in the endpoint of the integral of $P_{-i}$ over negative $t$, and for large $n$ the part of the integral close to this endpoint is negligible. So, they give almost the same intervals. For the lower bounds in Table~\ref{tab:lower}, the most extreme case is Beta$(2,8)$ with $n=10$, where the average difference between the true mean and the lower bound of ZD-rand is $30\%$ smaller than the one of LOOT-Bets. This is also the only setting where the bound of the original test is better than the one of LOOT-Bets, by $8\%$.

Without randomization, the test is conservative for small samples: its empirical coverage is between $0.95$ and $1$ for $n\le1000$, while the one of ZD-rand is between $0.94$ and $0.97$. For $n\le100$, its intervals are on average wider than the ones of the randomized STaR-Bets for all the laws. \citet{ZhuD26} also propose to use the minimum of $T_{\mathrm{bin}+}$ and of another p-value. I do not show it, because on these samples it reduces the mean width of the intervals by at most $4\%$ for $n\le30$, and by less than $0.1\%$ for $n=100$ and $n=1000$.

\noindent\textbf{The effect of the random draw.}
I also measured how much the interval depends on $U$. For each sample, I calculated the distance between the lower endpoints given by $U=0.05$ and by $U=0.95$, that is, the range that contains the lower endpoint for $90\%$ of the draws. Divided by the mean width of the interval and averaged over at least $400$ samples, for the seven laws this distance is between $0.04$ and $0.54$ for $n=10$, between $0.04$ and $0.34$ for $n=100$, and between $0.01$ and $0.04$ for $n=1000$. So, the draw matters for small samples, and much less for large ones.

\begin{table}[t]
\centering
\caption{Mean width of the two-sided $95\%$ intervals of ZD-rand and of the test of \citet{ZhuD26}, divided by the one of LOOT-Bets on the same samples. A number smaller than $1$ means a better interval than the one of LOOT-Bets.}
\label{tab:width}
\smallskip
\begin{tabular}{@{}lcccc@{\qquad}cccc@{}}
\hline
 & \multicolumn{4}{c}{ZD-rand} & \multicolumn{4}{c}{\citet{ZhuD26}}\\
Law & $n=10$ & $30$ & $100$ & $1000$ & $n=10$ & $30$ & $100$ & $1000$\\
\hline
 Bernoulli$(0.1)$ & $1.000$ & $1.000$ & $1.000$ & $1.000$ & $1.170$ & $1.116$ & $1.074$ & $1.026$\\
 Bernoulli$(0.5)$ & $1.000$ & $1.000$ & $1.000$ & $1.000$ & $1.105$ & $1.077$ & $1.047$ & $1.016$\\
 Three-point & $0.992$ & $1.000$ & $1.000$ & $1.000$ & $1.246$ & $1.201$ & $1.115$ & $1.036$\\
 Uniform$(0,1)$ & $0.996$ & $1.000$ & $1.000$ & $1.000$ & $1.207$ & $1.135$ & $1.080$ & $1.027$\\
 Beta$(0.5,0.5)$ & $0.999$ & $1.000$ & $1.000$ & $1.000$ & $1.166$ & $1.113$ & $1.067$ & $1.022$\\
 Beta$(2,8)$ & $0.926$ & $0.968$ & $0.998$ & $1.000$ & $1.219$ & $1.239$ & $1.158$ & $1.043$\\
 Beta$(20,20)$ & $0.963$ & $0.993$ & $1.000$ & $1.000$ & $1.320$ & $1.338$ & $1.229$ & $1.047$\\
\hline
\end{tabular}
\end{table}

\begin{table}[t]
\centering
\caption{Average difference between the true mean and the $95\%$ lower confidence bound for ZD-rand and the test of \citet{ZhuD26}, divided by the one of LOOT-Bets on the same samples. The bounds of ZD-rand larger than $1$ are set to $1$, because the observations are in $[0,1]$. A number smaller than $1$ means a better bound than the one of LOOT-Bets.}
\label{tab:lower}
\smallskip
\begin{tabular}{@{}lcccc@{\qquad}cccc@{}}
\hline
 & \multicolumn{4}{c}{ZD-rand} & \multicolumn{4}{c}{\citet{ZhuD26}}\\
Law & $n=10$ & $30$ & $100$ & $1000$ & $n=10$ & $30$ & $100$ & $1000$\\
\hline
 Bernoulli$(0.1)$ & $1.001$ & $1.000$ & $1.000$ & $1.000$ & $1.114$ & $1.110$ & $1.085$ & $1.030$\\
 Bernoulli$(0.5)$ & $1.000$ & $1.000$ & $1.000$ & $1.000$ & $1.137$ & $1.096$ & $1.056$ & $1.018$\\
 Bernoulli$(0.9)$ & $1.000$ & $1.000$ & $1.000$ & $1.000$ & $1.265$ & $1.168$ & $1.095$ & $1.033$\\
 Three-point & $0.982$ & $1.000$ & $1.000$ & $1.000$ & $1.303$ & $1.247$ & $1.137$ & $1.046$\\
 Uniform$(0,1)$ & $0.996$ & $1.000$ & $1.000$ & $1.000$ & $1.259$ & $1.167$ & $1.100$ & $1.033$\\
 Beta$(0.5,0.5)$ & $0.999$ & $1.000$ & $1.000$ & $1.000$ & $1.224$ & $1.135$ & $1.083$ & $1.026$\\
 Beta$(2,8)$ & $0.704$ & $0.894$ & $0.993$ & $1.000$ & $0.916$ & $1.082$ & $1.137$ & $1.066$\\
 Beta$(8,2)$ & $1.000$ & $1.000$ & $1.000$ & $1.000$ & $1.492$ & $1.408$ & $1.232$ & $1.038$\\
 Beta$(20,20)$ & $0.949$ & $0.984$ & $0.999$ & $1.000$ & $1.409$ & $1.423$ & $1.266$ & $1.055$\\
\hline
\end{tabular}
\end{table}

\end{document}

%% file: symbol.tex
\renewcommand{\Pr}{\field{P}}

\newcommand{\bc}{\boldsymbol{c}}

\newcommand{\by}{\boldsymbol{y}}

\newcommand{\bz}{\boldsymbol{z}}

\newcommand{\field}[1]{\mathbb{#1}}

\newcommand{\E}{\field{E}}

\DeclareMathOperator{\Wealth}{Wealth}

\AtBeginDocument{%
  \providecommand{\dd}{\,\mathrm{d}}%
  \providecommand{\allin}{x^{\mathrm{all}}}%
  \providecommand{\enough}{x^{\mathrm{just}}}%
}

%% file: optimal_bets_v5.bbl
\begin{thebibliography}{31}
\providecommand{\natexlab}[1]{#1}
\providecommand{\url}[1]{\texttt{#1}}
\expandafter\ifx\csname urlstyle\endcsname\relax
  \providecommand{\doi}[1]{doi: #1}\else
  \providecommand{\doi}{doi: \begingroup \urlstyle{rm}\Url}\fi

\bibitem[Clerico(2025)]{Clerico25}
E.~Clerico.
\newblock On the optimality of coin-betting for mean estimation.
\newblock \emph{International Journal of Approximate Reasoning}, 187:\penalty0
  109550, 2025.

\bibitem[Cover(1974)]{Cover74}
T.~M. Cover.
\newblock Universal gambling schemes and the complexity measures of
  {Kolmogorov} and {Chaitin}.
\newblock Technical Report~12, Department of Statistics, Stanford University,
  1974.

\bibitem[Deep et~al.(2026)Deep, Bassamboo, and Juneja]{deep2026}
V.~Deep, A.~Bassamboo, and S.~K. Juneja.
\newblock Asymptotic optimality theory of confidence intervals of the mean.
\newblock In \emph{Proceedings of the 29th International Conference on
  Artificial Intelligence and Statistics}, volume 300 of \emph{Proceedings of
  Machine Learning Research}, pages 1810--1818, 2026.

\bibitem[Dubins and Savage(1965)]{DubinsS65}
L.~E. Dubins and L.~J. Savage.
\newblock \emph{How to Gamble If You Must: Inequalities for Stochastic
  Processes}.
\newblock McGraw-Hill, New York, 1965.

\bibitem[Gaffke(2005)]{gaffke2005}
N.~Gaffke.
\newblock Three test statistics for a nonparametric one-sided hypothesis on the
  mean of a nonnegative variable.
\newblock \emph{Mathematical Methods of Statistics}, 14\penalty0 (4):\penalty0
  451--467, 2005.

\bibitem[Hoeffding(1977)]{hoeffding1977}
W.~Hoeffding.
\newblock Some incomplete and boundedly complete families of distributions.
\newblock \emph{The Annals of Statistics}, 5\penalty0 (2):\penalty0 278--291,
  1977.

\bibitem[Jun and Orabona(2019)]{JunO19}
K.-S. Jun and F.~Orabona.
\newblock Parameter-free online convex optimization with sub-exponential noise.
\newblock In \emph{Proceedings of the 32nd Conference on Learning Theory},
  volume~99 of \emph{Proceedings of Machine Learning Research}, pages
  1802--1823, 2019.

\bibitem[Larsson et~al.(2026)Larsson, Ramdas, and Ruf]{larssonRamdasRuf2026}
M.~Larsson, A.~Ramdas, and J.~Ruf.
\newblock Testing hypotheses generated by constraints.
\newblock \emph{Mathematics of Operations Research}, 2026.

\bibitem[Learned-Miller and Thomas(2020)]{learnedMillerThomas2020}
E.~Learned-Miller and P.~S. Thomas.
\newblock A new confidence interval for the mean of a bounded random variable.
\newblock \emph{arXiv preprint arXiv:1905.06208}, 2020.

\bibitem[Martinez-Taboada and Ramdas(2026)]{MartinezR26}
D.~Martinez-Taboada and A.~Ramdas.
\newblock {Gaussian}-efficient testing by betting on the mean of bounded data.
\newblock \emph{arXiv preprint arXiv:2608.21694}, 2026.

\bibitem[Ming et~al.(2026{\natexlab{a}})Ming, Ramdas, Shen, Wang, and
  Waudby-Smith]{ming2026}
J.~Ming, A.~Ramdas, Y.~Shen, R.~Wang, and I.~Waudby-Smith.
\newblock A triply efficient finite-sample confidence interval for bounded
  means.
\newblock \emph{arXiv preprint arXiv:2607.18661}, 2026{\natexlab{a}}.

\bibitem[Ming et~al.(2026{\natexlab{b}})Ming, Ramdas, Shen, Wang, and
  Waudby-Smith]{ming2026combining}
J.~Ming, A.~Ramdas, Y.~Shen, R.~Wang, and I.~Waudby-Smith.
\newblock Combining e-values using demi-supermartingales.
\newblock \emph{arXiv preprint arXiv:2603.10329}, 2026{\natexlab{b}}.

\bibitem[Neyman and Pearson(1933)]{neyman1933}
J.~Neyman and E.~S. Pearson.
\newblock On the problem of the most efficient tests of statistical hypotheses.
\newblock \emph{Philosophical Transactions of the Royal Society of London.
  Series A}, 231:\penalty0 289--337, 1933.

\bibitem[Orabona(2018)]{orabona2018}
F.~Orabona.
\newblock From betting to empirical {Bernstein} {LIL}.
\newblock Technical report, 2018.
\newblock Published later on arXiv, arXiv:2605.22124, 2026.

\bibitem[Orabona and Jun(2024)]{OrabonaJ21}
F.~Orabona and K.-S. Jun.
\newblock Tight concentrations and confidence sequences from the regret of
  universal portfolio.
\newblock \emph{{IEEE} Trans. Inf. Theory}, 70\penalty0 (1):\penalty0 436--455,
  2024.

\bibitem[Ordentlich and Cover(1998)]{ordentlichCover1998}
E.~Ordentlich and T.~M. Cover.
\newblock The cost of achieving the best portfolio in hindsight.
\newblock \emph{Mathematics of Operations Research}, 23\penalty0 (4):\penalty0
  960--982, 1998.

\bibitem[Owen(1972)]{owen1972}
G.~Owen.
\newblock Multilinear extensions of games.
\newblock \emph{Management Science}, 18\penalty0 (5, part 2):\penalty0 64--79,
  1972.

\bibitem[Ramdas and Manole(2026)]{ramdasManole2026}
A.~Ramdas and T.~Manole.
\newblock Randomized and exchangeable improvements of {Markov}'s, {Chebyshev}'s
  and {Chernoff}'s inequalities.
\newblock \emph{Statistical Science}, 41\penalty0 (1):\penalty0 121--142, 2026.

\bibitem[Romano and Wolf(2000)]{romanoWolf2000}
J.~P. Romano and M.~Wolf.
\newblock Finite sample nonparametric inference and large sample efficiency.
\newblock \emph{The Annals of Statistics}, 28\penalty0 (3):\penalty0 756--778,
  2000.

\bibitem[Schlag(2008)]{schlag2008}
K.~H. Schlag.
\newblock A new method for constructing exact tests without making any
  assumptions.
\newblock Technical Report 1109, Universitat Pompeu Fabra, 2008.

\bibitem[Shafer(2021)]{shafer2021}
G.~Shafer.
\newblock Testing by betting: a strategy for statistical and scientific
  communication.
\newblock \emph{Journal of the Royal Statistical Society Series A: Statistics
  in Society}, 184\penalty0 (2):\penalty0 407--431, 2021.

\bibitem[Stevens(1950)]{stevens1950}
W.~L. Stevens.
\newblock Fiducial limits of the parameter of a discontinuous distribution.
\newblock \emph{Biometrika}, 37\penalty0 (1--2):\penalty0 117--129, 1950.

\bibitem[Ville(1939)]{ville1939}
J.~Ville.
\newblock \emph{{\'E}tude critique de la notion de collectif}.
\newblock Gauthier-Villars, Paris, 1939.

\bibitem[Vlassis and Thomas(2026)]{vlassis2026}
N.~Vlassis and P.~S. Thomas.
\newblock An exact distribution-free test for means of nonnegative random
  variables.
\newblock \emph{Biometrika}, 2026.

\bibitem[Voráček(2024)]{Voracek24}
V.~Voráček.
\newblock Treatment of statistical estimation problems in randomized smoothing
  for adversarial robustness.
\newblock In \emph{Advances in Neural Information Processing Systems}, 2024.

\bibitem[Voráček and Orabona(2025)]{VoracekO25}
V.~Voráček and F.~Orabona.
\newblock {STaR-Bets}: sequential target-recalculating bets for tighter
  confidence intervals.
\newblock In \emph{Advances in Neural Information Processing Systems}, 2025.

\bibitem[Vovk and Wang(2021)]{vovkWang2021}
V.~Vovk and R.~Wang.
\newblock E-values: calibration, combination and applications.
\newblock \emph{The Annals of Statistics}, 49\penalty0 (3):\penalty0
  1736--1754, 2021.

\bibitem[Vovk and Wang(2024)]{VovkW24}
V.~Vovk and R.~Wang.
\newblock Merging sequential e-values via martingales.
\newblock \emph{Electronic Journal of Statistics}, 18\penalty0 (1):\penalty0
  1185--1205, 2024.

\bibitem[Waudby-Smith and Ramdas(2024)]{Waudby-SmithR24}
I.~Waudby-Smith and A.~Ramdas.
\newblock Estimating means of bounded random variables by betting.
\newblock \emph{Journal of the Royal Statistical Society Series B: Statistical
  Methodology}, 86\penalty0 (1):\penalty0 1--27, 2024.

\bibitem[Xu et~al.(2026)Xu, Liu, and Sutherland]{xuLiuSutherland2026}
N.~Xu, F.~Liu, and D.~J. Sutherland.
\newblock Bet imaginatively, not historically in independent-data sequential
  testing.
\newblock In \emph{Advances in Neural Information Processing Systems}, 2026.

\bibitem[Zhu and Duchi(2026)]{ZhuD26}
Y.~Zhu and J.~C. Duchi.
\newblock Finite-sample nonparametric mean tests: leave-one-out duality and
  asymptotic optimality.
\newblock \emph{arXiv preprint arXiv:2609.05360}, 2026.

\end{thebibliography}
